\documentclass[12pt]{article}
\usepackage{amssymb,bm} 
\usepackage{amsmath} 
\usepackage{amsthm} 
\usepackage{graphicx} 
\usepackage{tgtermes}
\usepackage{BOONDOX-cal} 
\usepackage[active]{srcltx} 
\usepackage{pdfsync} 
\usepackage{hyperref} 
\hypersetup{pdfborder=0 0 0}
\usepackage[top=1.05in,left=1.05in,right=1.05in,bottom=1.05in]{geometry} 

\counterwithin{equation}{section} 
\newtheorem{theorem}{{\sc Theorem}}[section]

\newtheorem{lemma}[theorem]{{\sc Lemma}}
\newtheorem{corollary}[theorem]{Corollary}

\newtheorem{definition}[theorem]{Definition}

\newcommand{\bb}[1]{\mathbb{ #1}}

\bmdefine\Bone{1}
\newcommand{\thus}{\Rightarrow}

\newcommand{\Sym}{\mathrm{Sym}}

\newcommand{\wk}[1]{{\buildrel #1\over\rightharpoonup}\:}
\newcommand{\weak}{\rightharpoonup\:}

\newcommand{\bra}[1]{\overline{#1}}

\newcommand{\Trc}{\mathrm{Tr}\,}

\newcommand{\cof}{\mathrm{cof}}
\newcommand{\rank}{\mathrm{rank}}
\newcommand{\tns}[1]{#1\otimes #1}
\newcommand{\hf}{\displaystyle\frac{1}{2}}
\newcommand{\nth}[1]{\displaystyle\frac{1}{#1}}

\newcommand{\dif}[2]{\displaystyle\frac{\partial #1}{\partial #2}}
\newcommand{\Grad}{\nabla}
\newcommand{\Div}{\nabla \cdot}

\newcommand{\Md}{\partial}

\newcommand{\Tld}[1]{\widetilde{#1}}

\newcommand{\av}[1]{\left\langle #1 \right\rangle}

\def\XXint#1#2#3{{\setbox0=\hbox{$#1{#2#3}{\int}$ }
\vcenter{\hbox{$#2#3$ }}\kern-.6\wd0}}

\newcommand\myatop[2]{\genfrac{}{}{0pt}{}{#1}{#2}}

\newcommand{\lump}[1]{\lbrace\skew{-14.7}\lbrace\!\!#1\!\!\skew{14.7}\rbrace\rbrace}

\newcommand{\mat}[4]{\left[\begin{array}{cc}
\displaystyle{#1}&\displaystyle{#2}\\[1ex]
\displaystyle{#3}&\displaystyle{#4}\end{array}\right]}
\newcommand{\vect}[2]{\left[\begin{array}{c}
\displaystyle{#1}\\[1ex]\displaystyle{#2}\end{array}\right]}

\newcommand{\bvp}{boundary value problem}
\newcommand{\rhs}{right-hand side}
\newcommand{\lhs}{left-hand side}
\newcommand{\mc}{microstructure}

\newcommand{\WLOG}{without loss of generality}

\newcommand{\IFF}{if and only if }

\newcommand{\Ga}{\alpha}
\newcommand{\Gb}{\beta}
\newcommand{\Gd}{\delta}
\newcommand{\Ge}{\epsilon}

\newcommand{\Gve}{\varepsilon}

\newcommand{\Gg}{\gamma}

\newcommand{\Gk}{\kappa}

\newcommand{\Gl}{\lambda}

\newcommand{\Gth}{\theta}

\newcommand{\GD}{\Delta}

\newcommand{\GL}{\Lambda}

\newcommand{\GO}{\Omega}

\bmdefine\BGa{\alpha}
\bmdefine\BGb{\beta}
\bmdefine\BGd{\delta}
\bmdefine\BGe{\epsilon}
\bmdefine\BGve{\varepsilon}
\bmdefine\BGf{\phi}
\bmdefine\BGvf{\varphi}
\bmdefine\BGg{\gamma}
\bmdefine\BGc{\chi}
\bmdefine\BGi{\iota}
\bmdefine\BGk{\kappa}
\bmdefine\BGl{\lambda}
\bmdefine\BGn{\eta}
\bmdefine\BGm{\mu}
\bmdefine\BGv{\nu}
\bmdefine\BGp{\pi}
\bmdefine\BGth{\theta}
\bmdefine\BGvth{\vartheta}
\bmdefine\BGr{\rho}
\bmdefine\BGvr{\varrho}
\bmdefine\BGs{\sigma}
\bmdefine\BGvs{\varsigma}
\bmdefine\BGt{\tau}
\bmdefine\BGj{\tau}
\bmdefine\BGu{\upsilon}
\bmdefine\BGo{\omega}
\bmdefine\BGx{\xi}
\bmdefine\BGy{\psi}
\bmdefine\BGz{\zeta}
\bmdefine\BGD{\Delta}
\bmdefine\BGF{\Phi}
\bmdefine\BGG{\Gamma}
\bmdefine\BGL{\Lambda}
\bmdefine\BGP{\Pi}
\bmdefine\BGT{\Theta}
\bmdefine\BGS{\Sigma}
\bmdefine\BGU{\Upsilon}
\bmdefine\BGO{\Omega}
\bmdefine\BGX{\Xi}
\bmdefine\BGY{\Psi}

\bmdefine\BFM{\mathfrak{M}}
\bmdefine\BFb{\mathfrak{b}}
\bmdefine\BFk{\mathfrak{k}}
\bmdefine\BFm{\mathfrak{m}}
\bmdefine\BFu{\mathfrak{u}}
\bmdefine\BFv{\mathfrak{v}}

\newcommand{\CA}{{\mathcal A}}
\newcommand{\CB}{{\mathcal B}}

\newcommand{\ClD}{{\mathcal D}}
\newcommand{\CE}{{\mathcal E}}

\newcommand{\CJ}{{\mathcal J}}
\newcommand{\CK}{{\mathcal K}}
\newcommand{\CL}{{\mathcal L}}
\newcommand{\CM}{{\mathcal M}}

\newcommand{\CP}{{\mathcal P}}

\newcommand{\CU}{{\mathcal U}}

\bmdefine\BCA{{\mathcal A}}
\bmdefine\BCB{{\mathcal B}}
\bmdefine\BCC{{\mathcal C}}
\bmdefine\BCD{{\mathcal D}}
\bmdefine\BCE{{\mathcal E}}
\bmdefine\BCF{{\mathcal F}}
\bmdefine\BCG{{\mathcal G}}
\bmdefine\BCH{{\mathcal H}}
\bmdefine\BCI{{\mathcal I}}
\bmdefine\BCJ{{\mathcal J}}
\bmdefine\BCK{{\mathcal K}}
\bmdefine\BCL{{\mathcal L}}
\bmdefine\BCM{{\mathcal M}}
\bmdefine\BCN{{\mathcal N}}
\bmdefine\BCO{{\mathcal O}}
\bmdefine\BCP{{\mathcal P}}
\bmdefine\BCQ{{\mathcal Q}}
\bmdefine\BCR{{\mathcal R}}
\bmdefine\BCS{{\mathcal S}}
\bmdefine\BCT{{\mathcal T}}
\bmdefine\BCU{{\mathcal U}}
\bmdefine\BCV{{\mathcal V}}
\bmdefine\BCW{{\mathcal W}}
\bmdefine\BCX{{\mathcal X}}
\bmdefine\BCY{{\mathcal Y}}
\bmdefine\BCZ{{\mathcal Z}}

\bmdefine\Bzr{ 0}
\bmdefine\Ba{ a}
\bmdefine\Bb{ b}
\bmdefine\Bc{ c}
\bmdefine\Bd{ d}
\bmdefine\Be{ e}
\bmdefine\Bf{ f}
\bmdefine\Bg{ g}
\bmdefine\Bh{ h}
\bmdefine\Bi{ i}
\bmdefine\Bj{ j}
\bmdefine\Bk{ k}
\bmdefine\Bl{ l}
\bmdefine\Bm{ m}
\bmdefine\Bn{ n}
\bmdefine\Bo{ o}
\bmdefine\Bp{ p}
\bmdefine\Bq{ q}
\bmdefine\Br{ r}
\bmdefine\Bs{ s}
\bmdefine\Bt{ t}
\bmdefine\Bu{ u}
\bmdefine\Bv{ v}
\bmdefine\Bw{ w}
\bmdefine\Bx{ x}
\bmdefine\By{ y}
\bmdefine\Bz{ z}
\bmdefine\BA{ A}
\bmdefine\BB{ B}
\bmdefine\BC{ C}
\bmdefine\BD{ D}
\bmdefine\BE{ E}
\bmdefine\BF{ F}
\bmdefine\BG{ G}
\bmdefine\BH{ H}
\bmdefine\BI{ I}
\bmdefine\BJ{ J}
\bmdefine\BK{ K}
\bmdefine\BL{ L}
\bmdefine\BM{ M}
\bmdefine\BN{ N}
\bmdefine\BO{ O}
\bmdefine\BP{ P}
\bmdefine\BQ{ Q}
\bmdefine\BR{ R}
\bmdefine\BS{ S}
\bmdefine\BT{ T}
\bmdefine\BU{ U}
\bmdefine\BV{ V}
\bmdefine\BW{ W}
\bmdefine\BX{ X}
\bmdefine\BY{ Y}
\bmdefine\BZ{ Z}

\newcommand{\SFC}{\mathsf{C}}

\newcommand{\SFE}{\mathsf{E}}

\newcommand{\SFJ}{\mathsf{J}}

\newcommand{\SFL}{\mathsf{L}}

\newcommand{\SFT}{\mathsf{T}}

\title{From exact relations for composite materials to weakly stable partial differential inclusions}
\author{Yury Grabovsky\thanks{Departement of Mathematics, Temple University,
    Philadelphia, PA 19122, USA,} \and Graeme W. Milton\thanks{Department of Mathematics, University of Utah, Salt Lake City, UT 84112, USA}}
\begin{document}
\maketitle
\begin{quotation}
  \emph{This paper is dedicated to our friend, collaborator and mentor Bob Kohn}
\end{quotation}

\begin{abstract}
  In this paper we illuminate the procedure that takes an exact relation
  or a link for composite materials and generates a weakly stable
  partial differential inclusion. The geometric part of the differential inclusion
  is usually a subset of some algebraic variety. A homogenization
  theorem for composite materials establishes weak stability for a
  certain subset of this variety that is determined by the boundedness and coercivity of the tensors in the exact relation. We show examples where
  the algebraic variety itself represents a weakly stable
  differential inclusion and other examples where only a subset of is weakly stable as one
  can find sequences of fields taking values in the algebraic variety and satisfying the required differential constraints that have weak limits outside the algebraic variety. The weakly stable partial differential inclusions that we encounter are either the level sets of null-Lagrangians or need inequalities on the algebraic variety. We do not know if this is universally the true when they are derived from exact relations. 
  Attention is drawn to the elasticity example where the exact relation consists of a rank 1 tensors plus a null-Lagrangian. In this case, it appears that the weakly stable set associated with the exact relation cannot be derived without recourse to the theory of exact relations in composites

\end{abstract}

\section{Introduction}
\label{sec:1.0}
Many nonlinear PDEs can be reformulated as partial differential
inclusions (PDI) \cite{kms03,dlesz09,lpkt21},  for example, relations
of the form
\begin{equation}
  \label{PDI}
  \Grad\Bu\in K,\quad K\subset\bb{R}^{N\times d},
\end{equation}
and the unknown $\Bu$ is a map from some
subset $\GO\subset\bb{R}^{d}$ to $\bb{R}^{N}$.  This formulation is also useful when the coefficients of the PDE are restricted to lie in certain position-independent sets. In particular,  consider composites having two phases with no restriction on the microgeometry with a constitutive law written in the generic form $\BJ(\Bx)=\BL(\Bx)\BE(\Bx)$ where $\BJ(\Bx)$ and $\BE(\Bx)$ are fields satisfying some differential constraints and $\BL(\Bx)$ takes the values $\BL_1$ or $\BL_2$. Then
the set $K$ consists of 
the union of two linear constraints on the pair  $(\BJ,\BE) $.  This reinterpretation of such constitutive laws, and their nonlinear counterparts, in terms of differential inclusions have found several uses: identifying possible (average current, average electric field) pairs in nonlinear periodic composites \cite{Milton:2000:BCN}; data-driven problems in elasticity \cite{cmo18,cmo20}; and boundary field equalities \cite{Milton:2019:ERG}.

Roughly speaking, we 
are interested in PDI's such that when one has  highly oscillatory
fields taking values in $K$  then any local average of these fields also takes  values in $K$. 
These  are called weakly stable partial differential inclusions
(WSPDI). A more precise definition requires one to speak about sequences of solutions.
For instance, if  $K$ consists of a pair of matrices that differ by a rank-one matrix, then there are oscillatory sequences
$\Grad\Bu_{n}\in K$, such that their $L^{2}$-weak limits no longer need to solve the
given PDI. One is therefore interested in cases when
this does not happen, i.e. in weakly stable partial differential
inclusions (WSPDI). 
\begin{definition}
  \label{def:WSPDI}
 A partial differential inclusion $\Grad\Bu\in K$ is called weakly
 stable, if every weak limit $\Grad\Bu$ of a sequence of solutions
 $\Grad\Bu_{n}$ of the partial differential inclusion in the weak
 $L^{2}$ topology is again a solution.
\end{definition}
We remark that even though our definition refers to fields that are
gradients, more general homogeneous differential constraints of
arbitrary order fit into this framework via the observation that if
the fields $F^{i}_{j_{1},\ldots,j_{m}}(\Bx)$, $i=1,\ldots,N$,
$j_{k}=1,\ldots,d$, $k=1,\ldots,m$ are completely
symmetric with respect to permutations of indices
$j_{1},\ldots,j_{m}$,  and are gradients
\[
F^{i}_{j_{1},\ldots,j_{m}}=\dif{U^{i,j_{1},\ldots,j_{m-1}}}{x^{j_{m}}},
\]
then there exists $\Bu:\GO\to\bb{R}^{N}$, such that
\[
F^{i}_{j_{1},\ldots,j_{m}}=\frac{\Md^{m}u^{i}}{\Md x^{j_{1}}\cdots\Md x^{j_{m}}}
\]
in the sense of distributions. That means that higher order
differential constraints can be incorporated into the geometry of the
set $K$, while retaining the form $\Grad\Bu\in K$ of the PDI. In
practice, however, it is helpful to specify the linear homogeneous differential
constraints explicitly, while describing the essential nonlinearities
by the geometry of the set $K$.

The importance of WSPDIs has been emphasized by
Tartar \cite{Tartar:1979:CCA}. A classic example of WSPDIs is the level set of a
null Lagrangian function, since such functions are weakly continuous.
Null Lagrangians have been fully characterized
\cite{Murat:1981:CPC,Ball:1981:NLW,gura22}.  Another class that has
received a lot of attention is when $K$ has no rank-one
connections. In this case one looks for additional conditions on $K$
which ensure that any weakly convergent sequence of solutions of the
differential inclusion is converging strongly, e.g.,
\cite{sver93b,domu95,caot09,jelo13}
thereby establishing that the differential inclusion is weakly
stable.

Here we give a host of examples  of WSPDIs arising from the theory of
exact relations in the theory of composites, i.e. in the theory of
homogenization. An exact relation is a submanifold $\bb{M}$ in the space of
of tensors of material properties, such when the tensors (not fields)  entering the constitutive law take values in this submanifold (satisfying some boundedness and coercivity conditions)
then the effective tensor also lies in this submanifold.
The exact relations theory 
\cite{Grabovsky:1998:EREa,Grabovsky:2000:ERE,mlt,grabk2}
provides a machinery for producing many G-closed sets described by equations,
rather than inequalities. As such these hold special appeal for producing a
multitude of examples of weakly stable partial differential
inclusions. They all can be directly expressed in the form
$\Grad\Bu\in K$.
A plethora of exact relations are given in the book \cite{grabk2}. (Other introductions to the subject of exact relations can be found in \cite{mlt, Milton:1997:CMM,Grabovsky:2004:AGC}. We will not examine all of these exact relations, only a representative but wide sample. The study of the remaining ones will be left to future work. 

Many of the studied WSPDIs arising from the theory of composites are level sets of null-Lagrangians. In all other examples
considered here, the  boundedness and coercivity conditions appear to be important for the WSPDI to hold: if they are removed one loses weak stability as shown by a counterexample of Sergio Conti (private communication that we generalized to further WSPDIs. In fact, we show that the  boundedness and coercivity conditions alone, even though they are inequalities, can imply equalities giving associated WSPDIs that we call fundamental. 

Our ultimate goal is to find WSPDIs that, as far as we know, cannot be derived without appealing to the theory of exact relations. Of particular interest is the exact relation, presented in section
\ref{sec:4} where the manifold consists of a rank one tensor plus a
null-Lagrangian. Here, by null-Lagrangian we mean a tensor $T$, whose
quadratic form is a null-Lagrangian.
The associated WSPDI is given by a system of cubic equations in the stresses and
strains---see (\ref{RPN}), which without the
accompanying inequalities do not represent a WSPDI. In this example,
we don't see any other way of establishing weak stability than
by using the theory of exact relations. So, this appears to be genuinely new type of WSPDI, fulfilling our goal to find such an example.

In this paper we take a slightly more general point of view with
regards to the differential constraints satisfied by a field $\BF$, in
the differential inclusion $\BF\in K$. Even
though formally one can always rewrite our differential inclusions
in the classical form $\hat{\BF}=\Grad\Bu\in\hat{K}$, in our framework, the field $\BF$ will satisfy a set of linear homogeneous partial
differential constraints with constant coefficients, as in the general
theory of homogenization \cite{mlt,grabk2}. For example, if
$\BF=e(\Bu)$, the symmetrized gradient of a vector field $\Bu$
(such as a strain field), our preferred form of the differential
inclusion will be $e(\Bu)\in K$, even though it can also
be written as $\Grad\Bu\in\hat{K}$, where
\[
\hat{K}=\{\hat{\BF}\in\bb{R}^{n\times n}:\hat{\BF}_{\rm sym}\in K\},\quad
\hat{\BF}_{\rm sym}=\frac{\hat{\BF}+\hat{\BF}^{T}}{2}.
\]
The main goal of the paper is to raise
new questions that have not been considered and to stimulate further
investigation in this important area of nonlinear analysis.

The paper is organized as follows. In Section \ref{sec:2.1} we begin by reviewing the  
general compensated compactness theorem \cite[Theorem~2.11g]{grabk2}. 
Next, in Section \ref{sec:2.2} we review
H-convergence for composite materials, where the  compensated compactness theorem provides the main driving engine. Both compensated compactness and H-convergence were first introduced, in a less general sense, in the seminal works of Murat and Tartar. Next, in Section \ref{sec:2.3}
we introduce the theory of Exact Relations and make contact with WSPDIs through two simple examples in the context of electrical conductivity. The rest of the paper is mainly devoted to  finding and examining WSPDIs associated with a wide range of exact relations. We write many of our WSPDIs as equalities but it is to be understood that they should be accompanied by inequalities resulting from boundedness and coercivity. Conti (private communication)  discovered an example
violating these inequalities where the WSPDI equalities are not weakly stable.
We have generalized his result to other WSPDIs.  In fact, our results indicate that either a WSPDI comes from a null-Lagrangian or the algebraic constraints are necessarily accompanied by some inequalities such as those
imposed by boundedness and coercivity. (We have not ruled out the possibility that weaker inequalities could suffice). We conclude the paper with a discussion.

\section{Effective properties of composites and exact relations}
\label{sec:2}
\setcounter{equation}{0}
\subsection{Compensated compactness theorem}
\label{sec:2.1}
In this paper we will use a general framework
\cite{mlt,Milton:2016:ETC,grabk2}
to describe composite materials encompassing a wide
variety of physical properties, such as thermal, electric, or elastics, as well
as coupled properties, such as piezoelectric or thermoelastic. In such a
framework \cite{grabk2}, the applied field $\Be(\Bx)$ produces a response field
$\Bj(\Bx)$, both taking values in a finite-dimensional inner product space $\bb{V}$, and satisfy constant coefficient PDEs, with the underlying
orthogonality structure. Specifically, we assume that
\begin{equation}
  \label{DC}
  \CA\Be=0,\quad\CB\Bj=0, 
\end{equation}
where $\CA$ and $\CB$ are homogeneous constant
coefficient operators 
\[
\CA=\sum_{|\Ga|=m}\BA_{\Ga}D^{\Ga},\quad \CB\Bu=\sum_{|\Ga|=m}\BB_{\Ga}D^{\Ga},
\]
where for each multi-index $\Ga=(\Ga_{1},\ldots,\Ga_{d})$,
$\Ga_{i}\in\bb{N}\cup\{0\}$ the operator $D^{\Ga}$ denotes the $m$-th
order partial derivative
\[
D^{\Ga}\Bu=\frac{\Md^{\Ga_{1}}\cdots\Md^{\Ga_{d}}\Bu}{\Md
  x_{1}^{\Ga_{1}}\cdots\Md x_{d}^{\Ga_{d}}},\quad|\Ga|=\Ga_{1}+\cdots+\Ga_{d}=m.
\]
The main structural assumption on the differential operators $\CA$ and
$\CB$ is the orthogonality condition
\begin{equation}
  \label{orth}
  \ker\BB(\BGx)\oplus\ker\BA(\BGx)=\bb{V},\quad\forall\BGx\in\bb{R}^{d}\setminus\{0\},
\end{equation}
where
\begin{equation}
  \label{symbols}
  \BA(\BGx)=\sum_{|\Ga|=m}\BA_{\Ga}\BGx^{\Ga},\qquad\BB(\BGx)=\sum_{|\Ga|=M}\BB_{\Ga}\BGx^{\Ga}, 
\end{equation}
and where $\BGx^{\Ga}=\xi_{1}^{\Ga_{1}}\cdots\xi_{d}^{\Ga_{d}}$.
The operators $\BA_{\Ga}$ and $\BB_{\Ga}$ are constant linear maps from $\bb{V}$
to some finite-dimensional vector space $\bb{W}$\footnote{The target
  spaces $\bb{W}_{\CA}$ and $\bb{W}_{\CB}$ of the linear maps $\BA_{\Ga}$
  and $\BB_{\Ga}$, respectively, can be different. However, their
  specific natures are irrelevant, and, \WLOG, we can make them into one and
  the same vector space $\bb{W}$ (e.g., $\bb{W}=\bb{W}_{\CA}\oplus\bb{W}_{\CB}$)
  for notational convenience.}.
It was shown in
\cite{raita19} that (\ref{orth}) is equivalent to the constant rank property
\begin{equation}
  \label{constrank}
  \rank\BA(\Bx)=\text{const},\quad\forall\BGx\in\bb{R}^{d}\setminus\{0\},
\end{equation}
in the sense that (\ref{constrank}) is equivalent to the existence of a linear
homogeneous constant coefficient differential operator $\CB$ satisfying (\ref{orth}).
We now define the orthogonal subspaces in the Hilbert space $L^{2}(\bb{R}^{d};\bb{V})$
\begin{equation}
  \label{Edef}
  \CE=\{\Be\in L^{2}(\bb{R}^{d};\bb{V}):\BA(\BGx)\hat{\Be}(\BGx)=0\ \forall\BGx\in\bb{R}^{d}\},
\end{equation}
\begin{equation}
  \label{Jdef}
  \CJ=\{\Bj\in L^{2}(\bb{R}^{d};\bb{V}):\BB(\BGx)\skew{6}\hat{\Bj}(\BGx)=0\ \forall\BGx\in\bb{R}^{d}\},
\end{equation}
where $\hat{f}(\BGx)$ denotes a Fourier transform of $f\in L^{2}(\bb{R}^{d})$.
The subspaces $\CE$ and $\CJ$ are mutually orthogonal and 
\begin{equation}
  \label{decomp}
  \CE\oplus\CJ=L^{2}(\bb{R}^{d};\bb{V}).
\end{equation}
For an open and bounded domain $\GO\subset\bb{R}^{d}$ we define the local spaces
\begin{equation}
  \label{Espdef}
  \CE(\GO)=\{\Be|\GO:\Be\in\CE\},\qquad
\CE_{0}(\GO)=\{\Be\in L^{2}(\GO;\bb{V}): X_{0}(\GO)\Be\in\CE\}, 
\end{equation}
\begin{equation}
  \label{Jspdef}
  \CJ(\GO)=\{\Bj|\GO:\Bj\in\CJ\},\qquad
\CJ_{0}(\GO)=\{\Bj\in L^{2}(\GO;\bb{V}): X_{0}(\GO)\Bj\in\CJ\}, 
\end{equation}
where $X_{0}(\GO)\Bf$ denotes the extension of $\Bf(\Bx)$ by zero outside of
$\GO$.
It is easy to verify that
$\CE_{0}(\GO)\subset\CJ(\GO)^{\perp}$, where $\perp$ denotes the
orthogonal complement in $L^{2}(\GO;\bb{V})$. Conversely, if $\Be\in L^{2}(\GO;\bb{V})$ is orthogonal
to every $\Bj\in\CJ(\GO)$, then
\[
\int_{\bb{R}^{d}}(\Bj,X_{0}(\GO)\Be)d\Bx=0
\]
for every $\Bj\in\CJ$, where $(\Bf,\Bg)$ denotes the inner product in $\bb{V}$. But that means that
$X_{0}(\GO)\Be\in\CE$. Thus, $\CJ(\GO)^{\perp}\subset \CE_{0}(\GO)$,
and we obtain the orthogonal decompositions
\[
L^{2}(\GO;\bb{V})=\CE_{0}(\GO)\oplus\bra{\CJ(\GO)}=\CJ_{0}(\GO)\oplus\bra{\CE(\GO)},
\]
where the overline denotes the closure of the set in
$L^{2}(\GO;\bb{V})$. We comment that the somewhat indirect definitions
(\ref{Espdef}) and (\ref{Jspdef}) of spaces $\CE(\GO)$ and $\CJ(\GO)$
do not make it obvious that fields in $\CE(\GO)$ and $\CJ(\GO)$ spaces
are $\CA$-free and $\CB$-free fields, respectively. The theorem below
establishes that this is indeed the case.
\begin{theorem}
  \label{th:Jspace}
  For any open set $\GO$ we have
\[
\bra{\CE(\GO)}\subset\Tld{\CE}(\GO)=\{\Bf\in L^{2}(\GO;\bb{V}):\CA\Bf=0\text{ in }\ClD'(\GO)\},
\]
  and
  \[
\bra{\CJ(\GO)}\subset\Tld{\CJ}(\GO)=\{\Bf\in L^{2}(\GO;\bb{V}):\CB\Bf=0\text{ in }\ClD'(\GO)\}.
\]
\end{theorem}
\begin{proof}
From the definition of distributional derivatives it is
immediate that
\[
\{\CA^{*}\BGf:\BGf\in C^{\infty}_{0}(\GO;\bb{W})\}^{\perp}=\Tld{\CE}(\GO),\quad
\{\CB^{*}\BGf:\BGf\in C^{\infty}_{0}(\GO;\bb{W})\}^{\perp}=\Tld{\CJ}(\GO),
\]
since the subspaces $\Tld{\CE}(\GO)$ and $\Tld{\CE}(\GO)$ are
closed. It is also obvious that
\begin{equation}
  \label{Etld}
 \{\CA^{*}\BGf:\BGf\in C^{\infty}_{0}(\GO;\bb{W})\}\subset\CJ_{0}(\GO)
\end{equation}
and
\begin{equation}
  \label{Jtld}
 \{\CB^{*}\BGf:\BGf\in C^{\infty}_{0}(\GO;\bb{W})\}\subset\CE_{0}(\GO)
\end{equation}
Therefore,
\[
  \bra{\CE(\GO)}=(\CJ_{0}(\GO))^{\perp}\subset \Tld{\CE}(\GO),\quad
  \bra{\CJ(\GO)}=(\CE_{0}(\GO))^{\perp}\subset \Tld{\CJ}(\GO).
\]
\end{proof}
We remark that inclusions in (\ref{Etld}) and (\ref{Jtld}) can be
strict, and henceforth the inclusions in Theorem~\ref{th:Jspace}.
For example, we can take $\CA=\GD$ and $\CB=0$, so that $\CE=\{0\}$
and $\CJ=L^{2}(\bb{R}^{d})$. However, $\Tld{\CE}(\GO)$ is the
space of all harmonic functions in $L^{2}(\GO)$.

The main property of the structure of subspaces $\CE$ and $\CJ$
defined above is the \emph{compensated compactness}\/ property. 
\begin{definition}
  \label{def:cc}
  Let $B_{1}$ denote the open unit ball in $\bb{R}^{d}$. We will say that the
  decomposition (\ref{decomp}) has the
  compensated compactness property, if $(\BE_{n},\BJ_{n})\wk{*}0$ in the sense
  of measures\footnote{The inner products
    $p_{n}(\Bx)=(\BE_{n}(\Bx),\BJ_{n}(\Bx))\in L^{1}(B_{1})$ are regarded
    as measures $p_{n}(\Bx)d\Bx$ in the Banach dual $(C_{0}(B_{1}))^{*}$, equipped
    with the weak-* topology in which convergence is denoted by $\wk{*}$.} on $B_{1}$, for every $\BE_{n}\in\CE(B_{1})$,
  $\BJ_{n}\in\CJ(B_{1})$ such that $\BE_{n}\weak\Bzr$, $\BJ_{n}\weak\Bzr$ in
  $L^{2}(B_{1};\bb{V})$, where we use $\weak$ to denote the weak
  convergence in $L^{2}(B_{1};\bb{V})$. Here the notation $(\Bf,\Bg)$
  denotes the inner product in $\bb{V}$.
\end{definition}
\begin{theorem}[Compensated compactness]
\label{th:cc}
Suppose that the spaces $\CE$ and $\CJ$ are given by (\ref{Edef}) and
(\ref{Jdef}), respectively. Then the decomposition (\ref{decomp}) has the
compensated compactness property.
\end{theorem}
The proof is in \cite[Theorem~2.11]{grabk2}.

\subsection{H-convergence}
\label{sec:2.2}
A heterogeneous material is described by a material tensor $\SFL\in
L^{\infty}(\GO;\CL(\bb{V}))$, which is required to be positive
definite. Here $\CL(\bb{V})$ denotes the space of all linear operators on $\bb{V}$.
Most commonly (but not in every situation) the material tensor $\SFL(\Bx)$ is also
symmetric. When we talk about composite materials we mean a sequence or a
family of material tensors $\SFL_{\Ge}(\Bx)$, $\Ge>0$, which oscillate
more and more rapidly in space as $\Ge\to 0^{+}$. For example, if $\SFL(\By)$ is $[0,1]^{d}$-periodic, then
periodic composites with cubic unit cells  could be described by the oscillatory family of material
tensors $\SFL_{\Ge}(\Bx)=\SFL(\Bx/\Ge)$. In general, the effective
tensor $\SFL_{*}(\Bx)$ of a composite material $\SFL_{\Ge}(\Bx)$
would be represented by the H-limit of $\SFL_{\Ge}$ \cite{Murat:1997:C,Murat:1978:CPC,Tartar:1990:MNA}.
\begin{definition}
  \label{def:Hconv}
We say that $\SFL_{\Ge}$ H-converges to $\SFL_{*}$, as $\Ge\to 0$, denoted by $\SFL_{\Ge}\wk{H}\SFL_{*}$, if for any $\Bf\in\CE_{0}(\GO)$ we have
$\Be_{\Ge}\weak \Be_{*}$ and
$\SFL_{\Ge}\Be_{\Ge}\weak\SFL_{*}\Be_{*}$ in $L^{2}(\GO;\bb{V})$, where
$\Be_{\Ge}\in\CE_{0}(\GO)$ is the unique solution of
$\CP_{\CE_{0}}\SFL_{\Ge}\Be_{\Ge}=\Bf$, and where $\CP_{\CU}$ denotes
the orthogonal projection operator in $L^{2}(\GO;\bb{V})$ onto the closed
subspace $\CU$.
\end{definition}
Implicit in Definition~\ref{def:Hconv} is the assumption that the
tensors of microscopic material properties $\SFL_{\Ge}$ are all
uniformly bounded and uniformly positive definite so that the \bvp\
$\CP_{\CE_{0}}\SFL_{\Ge}\Be_{\Ge}=\Bf$ is guaranteed to have a unique solution.

We will now need one more structural property of the differential operators
$\CA$ and $\CB$.
\begin{definition}
\label{def:cocan}
We say that the operator $\CB$ is cocanceling \cite{vansch13} if
\[
\bigcap_{|\BGx|=1}\ker\BB(\BGx)=\{0\}.
\]
\end{definition}
By (\ref{orth}) the operator $\CB$ is cocanceling \IFF
\begin{equation}
  \label{Enondegen}
  \sum_{|\BGx|=1}\ker\CA(\BGx)=\bb{V}.
\end{equation}
This property permits us to relate the global space $\CE$ and the
local space $\CE(\GO)$. Indeed, if $\Be\in\CE(\GO)$, then for all
$\Bx\in\GO$ we can write
\[
\Be(\Bx)=\int_{\bb{R}^{d}}\hat{\Be}(\BGx)e^{i\Bx\cdot\BGx}d\BGx,
\]
which makes it obvious that the fields $\Be(\Bx)$ take values in the
subspace
\[
\bb{V}_{\CA}=\sum_{|\BGx|=1}\ker\CA(\BGx)\subset\bb{V}.
\]
Thus, unless the operator $\CB$ is cocanceling nothing can be said
about the action of the operators $\SFL$ on the complement of
$\bb{V}_{\CA}$. In fact, we can always guarantee the cocanceling
property of $\CB$, by redefining $\bb{V}$ to be $\bb{V}_{\CA}$.

It was shown in \cite[Theorem~3.31]{grabk2} that if the spaces $\CE$ and $\CJ$ have the
compensated compactness property and (\ref{Enondegen}) holds, then
if $\SFL_{\Ge}\wk{H}\SFL_{*}$, then $\SFL_{\Ge}^{T}\wk{H}\SFL_{*}^{T}$, and
$\SFL_{\Ge}\wk{H}\SFL_{*}$ on any subdomain $\GO_{0}\subset\GO$.
The main method of application of the compensated compactness theorem is the
method of oscillatory test functions \cite{Tartar:1979:CCA}. In order
to apply it we need to be able to extract pointwise results from equalities of
inner products. Specifically, the following lemma has been proved in
\cite[Theorem~2.25]{grabk2}.
\begin{lemma}
  \label{lem:ptws}
Suppose that the operator $\CB$ is cocanceling. Let $\GO\subset\bb{R}$ be
open. If $(\Bf(\Bx),\Be(\Bx))=0$ for
a.e. $\Bx\in\GO$, for all $\Be\in\CE_{0}(\GO)$, then $\Bf=0$.
\end{lemma}

Since convergence of measures is local, the compensated compactness property is
equivalent to $(\Be_{n},\Bj_{n})\wk{*}(\Be,\Bj)$, in the sense of measures on
an open and bounded domain $\GO\subset\bb{R}^{d}$, provided 
\begin{equation}
  \label{ccstrong}
  \Be_{n}\weak\Be,\quad\Bj_{n}\weak\Bj,\quad\CP_{\CE_{0}(\GO)}\Bj_{n}\to\CP_{\CE_{0}(\GO)}\Bj,
\quad\CP_{\CJ_{0}(\GO)}\Be_{n}\to\CP_{\CJ_{0}(\GO)}\Be,
\end{equation}
where full arrows denote the strong convergence in
$L^{2}(\GO;\bb{V})$, and the half-arrows, the weak convergence.

Once we know that $\SFL_{n}\wk{H}\SFL_{*}$, much more can
be said, as theorem below establishes.
\begin{theorem}
  \label{th:Hc}
Suppose that $\SFL_{n}\wk{H}\SFL_{*}$. If $\Be_{n}\weak\Be$,
$\Bj_{n}=\SFL_{n}\Be_{n}$, $\Bj_{n}\weak\Bj$, while
$\CP_{\CJ_{0}(\GO)}\Be_{n}\to\Bf$, $\CP_{\CE_{0}(\GO)}\Bj_{n}\to\Bg$,
then $\Bj=\SFL_{*}\Be$.
\end{theorem}
\begin{proof}
  For any $\Be_{0}\in\CE_{0}(\GO)$ let
  $\Bf_{0}=\CP_{\CE_{0}(\GO)}\SFL^{T}_{*}\Be_{0}$. Let $\Be'_{n}$ be the solution
  of $\CP_{\CE_{0}(\GO)}\SFL_{n}^{T}\Be'_{n}=\Bf_{0}$. Then, by definition of
  H-convergence applied to the H-convergent sequence $\SFL_{n}^{T}$, we must
  have $\Be'_{n}\weak\Be_{0}$ and
  $\SFL_{n}^{T}\Be'_{n}\weak\SFL_{*}^{T}\Be_{0}$. By the compensated
  compactness theorem we have, on the one hand,
  $(\Be_{n},\SFL_{n}^{T}\Be'_{n})\wk{*}(\Be,\SFL_{*}^{T}\Be_{0})$.  On the
  other hand,
$
(\Be_{n},\SFL_{n}^{T}\Be'_{n})=(\Bj_{n},\Be'_{n})\wk{*}(\Bj,\Be_{0}).
$
By Lemma~\ref{lem:ptws} we conclude that $\Bj=\SFL_{*}\Be$
\end{proof}

One of the fundamental results of homogenization theory is H-compactness
\cite{muta97}, which has the following generalization
\cite[Theorem~3.3]{grabk2}. 
For $0<\Ga<\Gb$ we denote
\begin{equation}
  \label{Mabdef}
  \CM(\Ga,\Gb)=\{\SFL\in\CL(\bb{V}):(\SFL\Bu,\Bu)\ge\Ga|\Bu|^{2},\
(\SFL^{-1}\Bu,\Bu)\ge\Gb^{-1}|\Bu|^{2}\}. 
\end{equation}
where the first inequality is equivalent to the coercivity of $\SFL$, while the second inequality is equivalent to the boundedness of $\SFL$.
\begin{theorem}[H-compactness]
  \label{th:Hcomp}
Suppose that the operator $\CB$ is cocanceling. Let $\GO\subset\bb{R}^{d}$ be
open. Let the sequence $\SFL_{n}\in L^{\infty}(\GO;\CL(\bb{V}))$ be such that
$\SFL_{n}(\Bx)\in\CM(\Ga,\Gb)$ for a.e. $\Bx\in\GO$. Then $\{\SFL_{n}\}$ 
has an H-convergent subsequence, whose H-limit $\SFL_{*}(\Bx)$ must also satisfy
$\SFL_{*}(\Bx)\in\CM(\Ga,\Gb)$ for a.e. $\Bx\in\GO$. 
\end{theorem}
In this generality this theorem has been proved in
\cite[Theorem~3.3]{grabk2}.

In the analysis of effective properties of composite materials the G-closure
problem \cite{Lurie:1986:ECC} has received a lot of attention. It seeks to compute the set
$G(U)$ of all possible effective tensors $\SFL_{*}$ of \emph{periodic} composites made with a given
set of materials $U$. The main theorem here relates the G-closure set
$G(U)$ and the set of all possible
H-limits of sequences of material tensors with values in $U$,
\cite{tart2000,rait01,alla02,grabk2}. 
\begin{theorem}[Localization of H-closure]
  \label{th:Gloc}
Let $0<\Ga<\Gb$ and let $U\subset\CM(\Ga,\Gb)$ be a subset. By $G(U)$ we
denote the closure of the set of effective tensors of periodic composites made
with materials taken from the set $U$. If we denote $H(U)$ the set of all
H-limits of of sequences $\SFL_{n}$, satisfying $\SFL_{n}(\Bx)\in U$ for
a.e. $\Bx\in\GO$, then 
\[
H(U)=\{\SFL_{*}\in L^{\infty}(\GO;\bb{V}):\SFL_{*}(\Bx)\in G(U),\ a.e.\ \Bx\in\GO\}.
\]
\end{theorem}
In this generality the theorem has been proved in \cite[Theorem~3.8]{grabk2}.

\subsection{Exact relations and WSPDIs}
\label{sec:2.3}
Among G-closed sets those with empty interior, i.e., those that lie
in submanifolds of positive codimension in
$\CL^{+}(\bb{V})=\{\SFL\in\CL(\bb{V}):(L\Bu,\Bu)>0\ \forall\Bu\in\bb{V}\setminus\{0\}\}$, occupy a
special place. We call them
\emph{exact relations} \cite{Grabovsky:1998:ERC,Grabovsky:2000:ERE} because the equations describing the
exact relation submanifold would hold for effective tensor of any composite whose
constituents satisfy these equations. Hence, even though the effective
tensor of a composite depends on the microstructure, the relations
describing the submanifold hold exactly, regardless of the
microstructure. 
\begin{definition}
  A submanifold $\bb{M}$ of positive codimension in $\CL^{+}(\bb{V})$ is called
  an exact relation if the effective tensor $\SFL_{*}\in\bb{M}$ for
  any periodic composite $\SFL(\By)\in\bb{M}$.
\end{definition}
Exact relations are special because, unlike the more
general G-closure sets they are eminently computable.

We take a point of view similar to the one in \cite{cmo18,cmo20},
where we regard a constitutive relation $\Bj=\SFL\Be$ as an algebraic constraint
on the $\CA$-free and $\CB$-free fields $\Be$ and $\Bj$,
respectively. Such constraints are called \emph{partial differential
  inclusions} or \emph{partial differential relations}
\cite{grom13,kms03,dlesz09,lpkt21}. Since exact relations are stable
with respect to H-convergence, the corresponding partial differential
  inclusions (PDI) will be weakly stable, i.e. they will contain all
  weak limits of their solutions. The formal statement is the
  following theorem.
  \begin{theorem}
    \label{th:ER2WSPDI}
    Let $\bb{M}\subset\Sym^{+}(\bb{V})$ be an exact relation. For
    $0<\Ga<\Gb$ let
    \begin{equation}
      \label{ER2WSPDI}
K_{\Ga,\Gb}^{\bb{M}}=\{(\Be,\Bj)\in\bb{V}\oplus\bb{V}:\exists\SFL\in\CM(\Ga,\Gb)\cap\bb{M}:\Bj=\SFL\Be\}.
\end{equation}
Then
\[
\CK_{\Ga,\Gb}^{\bb{M}}=\{(\Be,\Bj)\in\CE(\GO)\times\CJ(\GO):(\Be(\Bx),\Bj(\Bx))\in
K_{\Ga,\Gb}^{\bb{M}}\}
\]
is a WSPDI.
\end{theorem}
\begin{proof}
  Suppose $(\Be_{n},\Bj_{n})\in \CK_{\Ga,\Gb}^{\bb{M}}$ is a sequence
  of solutions, such that $\Be_{n}\weak\Be$ and $\Bj_{n}\weak\Bj$ in
  the weak topology of $L^{2}(\GO;\bb{V})$. Then, by definition of
  $K_{\Ga,\Gb}^{\bb{M}}$ for a.e. $\Bx\in\GO$ there exists
  $\SFL_{n}(\Bx)\in\CM(\Ga,\Gb)\cap\bb{M}$, such that
  $\Bj_{n}=\SFL_{n}(\Bx)\Be_{n}$. By the H-compactness
  Theorem~\ref{th:Hcomp} there exists an H-convergent subsequence
  $\SFL_{n(k)}\wk{H}\SFL_{*}$. By the Localization principle
  Theorem~\ref{th:Gloc} $\SFL_{*}(\Bx)\in\CM(\Ga,\Gb)\cap\bb{M}$ for
  a.e. $\Bx\in\GO$, since $\CM(\Ga,\Gb)$ is G-closed and $\bb{M}$ is
  an exact relation. By Theorem~\ref{th:Hc} applied to the subsequence
  $n(k)$ we conclude that $\Bj(\Bx)=\SFL_{*}(\Bx)\Be(\Bx)$, i.e. that
  $(\Be,\Bj)\in \CK_{\Ga,\Gb}^{\bb{M}}$.
\end{proof}
Our idea is use Theorem~\ref{th:ER2WSPDI} to convert known exact
relations into WSPDIs by eliminating
the material moduli $\SFL\in\bb{M}$ from the constitutive relations,
thereby obtaining the explicit characterization of the corresponding
sets $K_{\Ga,\Gb}^{\bb{M}}$, as a system of equations on the
components of the fields $\Be$ and $\Bj$, augmented by inequalities
coming from the requirement that $\SFL\in\CM(\Ga,\Gb)$. A natural
question we will explore, is whether the accompanying inequalities are
necessary for equations to describe a WSPDI. In order to
obtain nontrivial equations in the description of
$K_{\Ga,\Gb}^{\bb{M}}$ we need $\dim\bb{V}>\dim\bb{M}$. In practice
this can always be achieved by ``cloning'' the exact relation
$\bb{M}$:
\[
\bb{M}_{m}=\{\bb{I}_{m}\otimes\SFL:\SFL\in\bb{M}\}\subset\CL(\bb{R}^{m}\otimes\bb{V}).
\]
By choosing $m$ sufficiently high so that
\[
\dim(\bb{R}^{m}\otimes\bb{V})=m\dim\bb{V}>\dim\bb{M}_{m}=\dim\bb{M}.
\]
In general, we can always choose $m=\dim\bb{V}$ and
consider block-matrices $\BE$ and $\BJ$, where
$\dim\bb{V}$ individual $\CE(\GO)$ and $\CJ(\GO)$ fields are arranged as columns of the
respective matrices $\BE$ and $\BJ$. If $\BJ=\SFL\BE$ and $\BE$ is an invertible matrix,
we can eliminate $\SFL$ by setting $\SFL=\BJ\BE^{-1}$. Here and
everywhere in this paper we will tacitly identify
$\CL(\bb{R}^{m},\bb{V})$ and $\bb{R}^{m}\otimes\bb{V}$ by using the
standard dot product in $\bb{R}^{m}$ to identify it with its dual $(\bb{R}^{m})'$. 
The algebraic constraints put on
the material tensor $\SFL$ by an exact relation then translate to the
algebraic constraints on the fields $\BE$ and $\BJ$ turning an exact
relation into a weakly stable PDI, or WSPDI, for short.

Links in the theory of composites are pairs of tensors $(\SFL_1,\SFL_2)$ confined to a submanifold such that if $(\SFL_1(\Bx),\SFL_2(\Bx))$  lie in this submanifold so do the 
associated pair of effective tensors $(\SFL_1^*,\SFL_2^*)$. By writing the constitutive laws
in the form 
\[
\vect{\Bj_{1}}{\Bj_{2}}=\SFL\vect{\Be_1}{\Be_{2}}, \quad\text{where}\quad
\SFL=\mat{\SFL_1}{0}{0}{\SFL_2}
\]
one sees that links are in fact exact relations for the tensor $\SFL$.

The goal of this paper is to explain how the homogenization theorem~\ref{th:Hc}
in general, and exact relations (ER) for composite materials, in
particular, give rise to examples of WSPDI. In this framework, the geometric part $K$ of the
PDI (\ref{PDI}) will invariably lie on an algebraic variety. In
some cases the equations defining this algebraic variety can be easily
written in terms of weakly continuous functions, making weak stability
obvious. For example, the well-known Keller-Dykhne exact relation for
2D conductivity \cite{Keller:1964:TCC,Dykhne:1970:CTD} written as $\bb{M}=\{\BGs\in\Sym^{+}(\bb{R}^{2}):\det\BGs=d_{0}\}$, where $\BGs$ is a
symmetric $2\times 2$ matrix of the anisotropic conductivity tensor of
a material. What it means is that any conducting 2D composite (periodic or not)
whose constituent conductivities lie in $\bb{M}$ will have its
effective conductivity tensor $\BGs_{*}(\Bx)\in\bb{M}$ for
a.e. $\Bx\in\GO$, where $\GO$ is a body physically occupied by the
composite. To illustrate our idea we will write the constitutive
relation $\Bj=\BGs\Be$ two times
\begin{equation}
  \label{twoeqs}
  \Bj_{1}=\BGs\Be_{1},\quad \Bj_{2}=\BGs\Be_{2}, 
\end{equation}
arranging the electric and current fields as columns of matrices\footnote{We use MATLAB's
  notation convention where $[\BA,\BB]$ denotes the horizontal concatenation of
  $m\times n_{1}$ and $m\times n_{2}$ matrices and $[\BA;\BB]$ denotes
  the vertical concatenation of $m_{1}\times n$ and $m_{2}\times n$ matrices.} 
\[
\BE=[\Be_{1},\Be_{2}],\quad\BJ=[\Bj_{1},\Bj_{2}].
\]
We can then rewrite (\ref{twoeqs}) in the matrix form
$\BJ=\BGs\BE$. Then, formally solving for $\BGs$ we write
$\BGs=\BJ\BE^{-1}$. Then, the Keller-Dykhne exact relation
\[   \bb{M}(d_0)=\{\BGs~|~\BGs^T=\BGs,~\det\BGs=d_0\}
\]
when written
in terms of the fields $\Be_{i}$, $\Bj_{i}$ becomes
\[
\BE^{-T}\BJ^{T}=\BJ\BE^{-1},\quad\det(\BJ\BE^{-1})=d_{0},
\]
implying
\[
\BJ^{T}\BE=\BE^{T}\BJ,\quad\det\BJ=d_{0}\det\BE.
\]
We note that since the columns of $\BE$ are curl-free fields
$\Be_{1}=\Grad\phi_{1}$, $\Be_{2}=\Grad\phi_{2}$, then
$\det(\BE)=\det(\Grad[\phi_{1};\phi_{2}])$ is a weakly
continuous function of $\BE$. The columns of the matrix $\BJ$ are
divergence free, which in two dimensions can be written as
$\BJ=\BR_{\perp}\BE'$, where $\BE'$ has curl-free columns, where
\[ \BR_{\perp}=\mat{0}{1}{-1}{0}
\]
is the matrix for a $90^\circ$ rotation.
Thus, $\det\BJ=\det(\BR_{\perp}\BE')=\det(\BE')$
. Hence, $\det\BJ$ is a weakly continuous function. Finally, the
components of matrices $\BJ^{T}\BE$ $\BE^{T}\BJ$ are dot products of
curl-free and divergence-free fields, which are weakly continuous due
to the compensated compactness property Theorem~\ref{th:cc}.

If we consider non-symmetric conductivity tensors, as in the context
of the 2D Hall effect conductivity \cite{Milton:1988:CHE,Grabovsky:2009:AGT}, then the analog of the
Keller-Dykhne relation is the relation
\begin{equation}
  \label{HKD}
  \bb{M}(d_0, r_0)=\{\BGs=\BGs_s+r\BR_{\perp}:\BGs_s>0,\ \BGs_s^{T}=\BGs_s,\ \det\BGs_s+(r-r_{0})^{2}=d_{0}\}. 
\end{equation}
Eliminating $\BGs$ from the pair of constitutive relations written in
matrix form as $\BJ=\BGs\BE$, we obtain $\BGs=\BJ\BE^{-1}$. The exact
relation $\bb{M}(d_0,r_0)$ can be written as
$\det(\BGs-r_{0}\BR_{\perp})=d_{0}$, and therefore, becomes the relation
\[
\det(\BJ\BE^{-1}-r_{0}\BR_{\perp})=d_{0}.
\]
Rewriting this relation as
\begin{equation}
  \label{HKDeq}
  \det(\BR_{\perp}\BJ+r_{0}\BE)=d_{0}\det\BE 
\end{equation}
we once again see that ER (\ref{HKD}) corresponds to a WSPDI:
\[
\CK=\{(\BE,\BJ)\in\CE(\GO)\otimes\bb{R}^{2}\times\CJ(\GO)\otimes\bb{R}^{2}: \det(\BR_{\perp}\BJ+r_{0}\BE)=d_{0}\det\BE\}
\]
since (\ref{HKDeq}) is written in terms of the weakly continuous
functions of $\BE$ and $\BJ$.

\section{Universal ERs and links, and their WSPDIs}
\label{sec:3}
\setcounter{equation}{0}
In this section we will consider universal exact relations and links that don't
depend on the specific differential constraints, and hold as a
consequence of the compensated compactness that leverages the orthogonality structure (\ref{orth}).
\subsection{Symmetric material tensors}
\label{sec:3.1}
The most well-known ER is
$\Sym(\bb{V})$
says that the effective tensor $\SFL_{*}$ of any composite $\SFL_{\Ge}$ made of
symmetric materials $\SFL_{\Ge}^{T}=\SFL_{\Ge}$, must be symmetric,
i.e. $\SFL_{*}^{T}=\SFL_{*}$. This exact relation is written concisely
as $\SFL^{T}=\SFL$, since the effective tensor of any composite taken
from the manifold described by $\SFL^{T}=\SFL$, must belong  to the same
manifold. We rewrite this in terms of the fields by formally
eliminating $\SFL$ from the matrix equation $\BJ=\SFL\BE$, and
substituting its expression $\SFL=\BJ\BE^{-1}$ into the exact relation
\[
\BE^{-T}\BJ^{T}=\BJ\BE^{-1}.
\]
This implies
\begin{equation}
  \label{symL}
  \BJ^{T}\BE=\BE^{T}\BJ.
\end{equation}
By the compensated compactness theorem~\ref{th:cc} the differential
inclusion
\begin{equation}
  \label{goodPDI}
  \CK=\{(\BE,\BJ)\in\CE(\GO)\otimes\bb{R}^{m}\times\CJ(\GO)\otimes\bb{R}^{m}:\BJ^{T}\BE=\BE^{T}\BJ\}
\end{equation}
is weakly stable. This example raises the question whether all exact
relations can be rewritten in terms of fields by means of weakly
continuous functions. In the next subsection we will see that the
answer is in general ``no''.

\subsection{Trivial link and the fundamental WSPDI}
\label{sec:3.2}
The trivial link between two composite materials says that if
$\SFL_{n}^{(1)}=\SFL_{n}^{(2)}$, then $\SFL_{*}^{(1)}=\SFL_{*}^{(2)}$,
where $\SFL_{*}^{(j)}$ is the $H$-limit of the sequence
$\SFL_{n}^{(j)}$. To derive the corresponding WSPDI, we
consider two lists of $\CE(\GO)$ and $\CJ(\GO)$ fields, in which the
individual fields are arranged as columns of the
respective matrices $\BE_{1}$, $\BE_{2}$, $\BJ_{1}$, $\BJ_{2}$. 
We then require that
\begin{equation}
  \label{JLE}
  \BJ_{1}=\SFL\BE_{1},\quad \BJ_{2}=\SFL\BE_{2}. 
\end{equation}
Assuming that $\BE_{1}$ is an invertible matrix,
we can eliminate $\SFL$ and obtain the relation
\begin{equation}
  \label{Schur}
  \BJ_{2}-\BJ_{1}\BE_{1}^{-1}\BE_{2}=0.
\end{equation}
We can generalize relation (\ref{Schur}) to the case where $\BE_{1}$ is not invertible:
\begin{equation}
  \label{kerEinJ}
  \ker(\BE)\subset\ker(\BJ), 
\end{equation}
where the rectangular matrices $\BE$ and $\BJ$ have the block structure
\[
\BE=[\BE_{1},\BE_{2}],\quad \BJ=[\BJ_{1},\BJ_{2}].
\]
Indeed, if the block $\BE_{1}$ is invertible, then the matrix $\BE$ has rank $n=\dim\bb{V}$, 
and $\ker(\BE)$ has the structure
\[
\ker(\BE)=\{[\Bu_{1};\Bu_{2}]\in\bb{R}^{m}:\Bu_{1}=-\BE_{1}^{-1}\BE_{2}\Bu_{2},\ \Bu_{2}\in\bb{R}^{m-n}\}.
\]
Equation (\ref{Schur}) implies that for any $\Bu\in\ker(\BE)$
\[
\BJ\Bu=-\BJ_{1}\BE_{1}^{-1}\BE_{2}\Bu_{2}+\BJ_{2}\Bu_{2}=0.
\]
Since the material tensor $\SFL$ is positive definite, and therefore
invertible, then the relation $\BJ=\SFL\BE$ can also be written as
$\BE=\SFL^{-1}\BJ$. Hence, the roles of $\BE$ and $\BJ$ can be
switched, and we obtain an algebraic representation of the original
trivial link $\SFL_{1}=\SFL_{2}$:
\begin{equation}
  \label{kerEJ}
  \ker(\BE)=\ker(\BJ).
\end{equation}
Indeed, relation (\ref{kerEJ}) implies that there exists an invertible
linear map $\SFL\in\CL(\bb{V})$, such that $\BJ=\SFL\BE$.
The corresponding partial differential inclusion
\begin{equation}
  \label{badPDI}
  \CK'=\{(\BE,\BJ)\in\CE(\GO)\otimes\bb{R}^{m}\times\CJ(\GO)\otimes\bb{R}^{m}:\ker(\BE)=\ker(\BJ)\}
\end{equation}
does not require the assumption of invertibility of a submatrix of
$\BE$ and could be regarded as an analog of (\ref{goodPDI})
corresponding to the universal exact relation
\[
\bb{M}=\left\{\mat{\SFL}{0}{0}{\SFL}:\SFL>0\right\}.
\]
In this case, however, the PDI (\ref{badPDI}) is not explicitly
described in terms of weakly continuous functions of $\BE$ and $\BJ$,
and raises the question whether (\ref{badPDI}) is an example of WSPDI, whose weak stability is based on a different mechanism beyond the weak continuity of null-Lagrangians. 

The answer to this question turned out to be negative: the PDI  (\ref{badPDI}) is not weakly stable. This is shown by the following example due to Sergio Conti\footnote{private communication}. Let

\[
  \BE_{1}^{(n)}=\mat{0}{1}{1}{0},\quad \BJ_{1}^{(n)}=\mat{g(nx_{2})}{0}{0}{g(nx_{1})}, \]
  \[ \quad\BE_{2}^{(n)}=\mat{0}{g(nx_{1})}{g(nx_{2})}{0},
 \quad\BJ_{2}^{(n)}=\mat{g(nx_{2})^{2}}{0}{0}{g(nx_{1})^{2}},
\]
where $g(y)$ is a non-constant, positive, 1-periodic smooth function.
The columns of $\BE_{1}^{(n)}$, $\BE_{2}^{(n)}$ are curl-free, while
the columns of $\BJ_{1}^{(n)}$, $\BJ_{2}^{(n)}$ are
divergence-free. It is easy to check that
\[
\ker([\BE_{1}^{(n)},\BE_{2}^{(n)}])=\ker([\BJ_{1}^{(n)},\BJ_{2}^{(n)}])
\]
for all $(x_{1},x_{2})\in\bb{R}^{2}$. In particular,
$\BE_{1}^{(n)}$, $\BE_{2}^{(n)}$, $\BJ_{1}^{(n)}$, $\BJ_{2}^{(n)}$ satisfy
(\ref{Schur}). However, their weak limits
\[
  \BE_{1}^{0}=\mat{0}{1}{1}{0},\quad \BJ_{1}^{0}=\mat{\av{g}}{0}{0}{\av{g}},
\]
\[ \BE_{2}^{0}=\mat{0}{\av{g}}{\av{g}}{0},
  \quad\BJ_{2}^{0}=\mat{\av{g^{2}}}{0}{0}{\av{g^{2}}},
\]
where $\av{g}$ is the average of $g(y)$ over a period,
fail  to satisfy both (\ref{Schur}) and (\ref{kerEJ}), since $\av{g}^{2}\not=\av{g^{2}}$. Nonetheless, the manifold
\begin{equation}
  \label{genER}
  \left\{\mat{\SFL}{0}{0}{\SFL}:\SFL\in\CL^{+}(\bb{V})\right\}
\end{equation}
is an exact relation and therefore must correspond to a weakly stable
differential inclusion. In other words a subset of the PDI
(\ref{badPDI}) must be weakly stable. To describe it we
augment (\ref{kerEJ}) by
inequalities equivalent to the existence of $\SFL\in\CM(\Ga,\Gb)$,
given by (\ref{Mabdef}), such that (\ref{JLE}) holds. The reason for
that is that  according to Theorem~\ref{th:Hcomp}, the sets
$\CM(\Ga,\Gb)$ are G-closed, compact subsets of $\CL^{+}(\bb{V})$,
such that
\[
\CL^{+}(\bb{V})=\bigcup_{0<\Ga<\Gb}\CM(\Ga,\Gb).
\]
The weak
stability of such PDI is guaranteed by Theorem~\ref{th:Hcomp}. We observe
that the two equations in (\ref{JLE}) can be written as a single
equation $\BJ=\SFL\BE$, where
the columns of $\BE$ and $\BJ$ are matrices consisting of columns of $\BE_{1}$, followed by
columns of $\BE_{2}$, and columns of $\BJ_{1}$, followed by
columns of $\BJ_{2}$, respectively. The inequalities that the fields
$\BE(\Bx)\in\bb{V}\otimes\bb{R}^{m}$, and
$\BJ(\Bx)\in\bb{V}\otimes\bb{R}^{m}$ must satisfy to guarantee that
$\SFL(\Bx)\in\CM(\Ga,\Gb)$ are
\begin{equation}
  \label{Mabu}
(\BE\Bu,\BJ\Bu)\ge\Ga|\BE\Bu|^{2},\quad
(\BE\Bu,\BJ\Bu)\ge\Gb^{-1}|\BJ\Bu|^{2},\quad\forall\Bu\in\bb{R}^{m}.
\end{equation}
What is surprising is that equalities (\ref{Schur}) and (\ref{kerEJ})
are implied by inequalities (\ref{Mabu}). Indeed, if $\Bu\in\ker\BE$,
then the second inequality in (\ref{Mabu}) implies that
$\Bu\in\ker\BJ$, while if $\Bu\in\ker\BJ$,
then the first inequality in (\ref{Mabu}) implies that
$\Bu\in\ker\BE$, establishing (\ref{kerEJ}). To prove (\ref{Schur}),
we write $\BE=[\BE_{1},\BE_{2}]$, and $\BJ=[\BJ_{1},\BJ_{2}]$, where
$\BE_{1},\BJ_{1}\in\CL(\bb{R}^{n};\bb{V})$ and
$\BE_{2},\BJ_{2}\in\CL(\bb{R}^{m-n};\bb{V})$. We also assume that $\BE_{1}$ is a bijection. Then
for arbitrary $\Bu_{2}\in\bb{R}^{m-n}$, the vector
$\Bu=[-\BE_{1}^{-1}\BE_{2}\Bu_{2};\Bu_{2}]\in\bb{R}^{m}$ is in
$\ker(\BE)$. But then this vector must be in $\ker(\BJ)$, which means
that $-\BJ_{1}\BE_{1}^{-1}\BE_{2}\Bu_{2}+\BJ_{2}\Bu_{2}=0$ for any
$\Bu_{2}\in\bb{R}^{m-n}$, establishing (\ref{Schur}). We now show that
(\ref{Mabu}) defines a WSPDI
  \begin{equation}
    \label{Kgen}
    \CK_{\Ga,\Gb}^{m}=\{\BE\in\CE(\GO)\otimes\bb{R}^{m},\
\BJ\in\CJ(\GO)\otimes\bb{R}^{m}: \text{  (\ref{Mabu}) holds}\}.
\end{equation}
\begin{theorem}
  The differential inclusion (\ref{Kgen}) is weakly stable.
\end{theorem}
\begin{proof}
Suppose the sequence $(\BE_{n},\BJ_{n})\in\CK^{m}_{\Ga,\Gb}$ is such
that $\BE_{n}\weak\BE_{0}$ and $\BJ_{n}\weak\BJ_{0}$ in $L^{2}(\GO;\bb{V}\otimes\bb{R}^{m})$. Then
for any $\Bu\in\bb{R}^{m}$ the fields $\Be_{n}=\BE_{n}\Bu$ belong to $\CE(\GO)$, as a
linear combination of columns of $\BE_{n}$. Similarly,
$\Bj_{n}=\BJ_{n}\Bu$ is a sequence of fields in $\CJ(\GO)$. In
addition, $\Be_{n}\weak\Be_{0}=\BE_{0}\Bu$, and $\Bj_{n}\weak\Bj_{0}=\BJ_{0}\Bu$.
Therefore, by the
compensated compactness Theorem~\ref{th:cc}
\[(\BE_{n}\Bu,\BJ_{n}\Bu)=(\Be_{n},\Bj_{n})\wk{*}(\Be_{0},\Bj_{0})=(\BE_{0}\Bu,\BJ_{0}\Bu),\] while if
$|\BE_{n}\Bu|^{2}\wk{*}\mu_{\Bu}$, then by convexity of the norm,
$\mu_{\Bu}\ge|\BE_{0}\Bu|^{2}$ in the sense of measures. Similarly, if
$|\BJ_{n}\Bu|^{2}\wk{*}\nu_{\Bu}$, then by convexity of the norm,
$\nu_{\Bu}\ge|\BJ_{0}\Bu|^{2}$ in the sense of measures. But then,
letting $w\text{-}\lim$ denote the weak-* limit in $(C_{0}(\GO))^{*}$,
and passing to the limit in inequalities (\ref{Mabu}), we obtain
\[
(\BE_{0}\Bu,\BJ_{0}\Bu)
=w\text{-}\!\!\lim_{n\to\infty}(\BE_{n}\Bu,\BJ_{n}\Bu)\ge
\Ga w\text{-}\!\!\lim_{n\to\infty}|\BE_{n}\Bu|^{2}=
\Ga\mu_{\Bu}\ge\Ga|\BE_{0}\Bu|^{2},
\]
and similarly,
\[
(\BE_{0}\Bu,\BJ_{0}\Bu) =w\text{-}\!\!\lim_{n\to\infty}(\BE_{n}\Bu,\BJ_{n}\Bu)\ge\Gb^{-1}w\text{-}\!\!\lim_{n\to\infty}|\BJ_{n}\Bu|^{2}=\Gb^{-1}\nu_{\Bu}\ge\Gb^{-1}|\BJ_{0}\Bu|^{2}.
\]
Therefore, $(\BE_{0},\BJ_{0})\in\CK^{m}_{\Ga,\Gb}$.
\end{proof}
Thus, the weak stability of the PDI  (\ref{Kgen}) is established through compensated compactness and convexity. We call this WSPDI the fundamental WSPDI.
Generically, the WSPDI  (\ref{Kgen}) implies equality (\ref{kerEJ}) with kernels guaranteed to be nontrivial when $m-n>0$, and genuine inequalities implied by (\ref{Mabu}) that  hold for all $\Bu$ not in these kernels.

\subsection{Uniform field relations}
\label{sec:3.3}
Uniform field relations (UFR) \cite{Cribb:1968:STE,Dvorak:1990:UFH,Lurie:1997:ECC} are
physically trivial, but they provide an important class of nontrivial
exact relations, since representing an exact relation as a UFR is
non-trivial. Examples include the Hill exact relations
\cite{Hill:1963:EPR,Hill:1964:TMP,Lurie:1984:ESS} in elasticity and Milgrom-Shtrikman
relations \cite{Milgrom:1989:LRT} in thermoelectricity, and Benveniste
and Dvor\'ak's exact
relations \cite{Benveniste:1992:UFU} in piezoelectricity.  They say that if every
constituent material in a composite or a heterogeneous structure has
the same response to one or more constant applied fields, then so does
the composite or the structure. For a single applied field $\Be_0$
with response $\Bj_0$ this is expressible mathematically as an exact
relation
\[
\bb{M}(\Be_0,\Bj_0)=\{\SFL\in\CL^{+}(\bb{V}):\SFL\Be_{0}=\Bj_{0}\}.
\]
The corresponding WSPDI has the form (\ref{Kgen}), where the last
column of $\BE(\Bx)$ is a constant vector $\Be_{0}$ and the last
column of $\BJ(\Bx)$ is $\Bj_{0}$. 
It
is obvious that such a modification of the PDI (\ref{Kgen}) is weakly stable. When there are two or more applied fields, each has an associated WSPDI, implying that the intersection of them is also a WSPDI. 

\subsection{Complex-valued material tensors.}
\label{sec:3.4}
Since the differential constraints $\CA\Be=0$ and $\CB\Bj=0$ are real,
they can be complexified, so that the fields $\Be$ and $\Bj$ are
complex-valued, while their real and imaginary parts satisfy the
differential constraints. The theory of homogenization works equally well with complex valued
fields and complex-valued material tensors as long as the Lax-Milgram
theorem applies \cite{Golden:1983:BEP}.
We observe that splitting $\Be$, $\Bj$ and $\SFL$ into the real and
imaginary parts we obtain that the complex constitutive relation
$\Bj_{1}+i\Bj_{2}=(\SFL_{1}+i\SFL_{2})(\Be_{1}+i\Be_{2})$ becomes
\[
\vect{\Bj_{1}}{\Bj_2}=\mat{\SFL_{1}}{-\SFL_{2}}{\SFL_{2}}{\SFL_{1}}\vect{\Be_{1}}{\Be_2}.
\]
The corresponding universal ER is
\begin{equation}
  \label{complexER}
    \bb{M}=\left\{\bb{L}=\mat{\SFL_{1}}{-\SFL_{2}}{\SFL_{2}}{\SFL_{1}}:\SFL_{1}\in\CL^{+}(\bb{V}),\
    \SFL_{1}^{\rm sym}+\SFL_{2}^{\rm skew}(\SFL_{1}^{\rm sym})^{-1}\SFL_{2}^{\rm skew}>0\right\}. 
\end{equation}
Observe that for any complex number $c$ the real
and imaginary parts of $c\Be$ and $c\Bj$ will also satisfy their
respective differential constraints. If $\SFL(\Bx)$ is a
complex-valued matrix of material properties, and $\Bj=\SFL(\Bx)\Be$,
while $\Be\in\CE(\GO)\otimes\bb{C}$, $\Bj\in\CJ(\GO)\otimes\bb{C}$, then
$\Bj'=e^{i\Gg}\Bj\in\CJ(\GO)\otimes\bb{C}$ and $\Bj'=e^{i\Gg}\SFL(\Bx)\Be$. 
Hence, instead of demanding the inequalities in (\ref{complexER}) we may
demand that there exists a constant $\Gg\in\bb{R}$,
such that
\begin{equation}
  \label{gammapd}
  \Re(e^{i\Gg}\SFL\Be,\Be)>0\quad \forall\Be\in\bb{V}\otimes\bb{C},
\end{equation}
where $(\Bu,\Bv)$ now denotes complex-hermitian inner product on
$\bb{V}\otimes\bb{C}$, and where $\Re$ denotes the operation of taking
the real part of a complex number.
We pass from (\ref{gammapd}) to the corresponding WSPDI in the same
fashion as when we passed from (\ref{genER}) to (\ref{Kgen}). It is
most convenient to write this WSPDI in terms of complex valued fields 
$\BE\in\CE(\GO)\otimes\bb{C}^{m}$, $\BE\in\CJ(\GO)\otimes\bb{C}^{m}$,
in which case
the corresponding WSPDI 
reads
\begin{equation}
  \label{MabuC}
\Re[e^{i\Gg}(\BE\Bu,\BJ\Bu)]\ge\Ga|\BE\Bu|^{2},\quad
\Re[e^{i\Gg}(\BE\Bu,\BJ\Bu)]\ge\Gb^{-1}|\BJ\Bu|^{2},\quad\forall\Bu\in\bb{C}^{m}.
\end{equation}

\subsection{The Milgrom-Shtrikman link}
\label{sec:3.5}

Let us recall the well-known universal Milgrom-Shtrikman link
\cite{Milgrom:1989:LRP,Milgrom:1989:LRT,Milgrom:1990:LRG}, also known
as the Milgrom-Shtrikman covariance transformation. The
link was originally formulated in the context of multi-field physics, whereby $p$
curl-free fields were coupled to $p$ divergence-free fields. We
generalize this to the setting of general differential constraints
described in Section~\ref{sec:2}.

Let $\BE(\Bx)$ and $\BJ(\Bx)$ be matrices with $m$ columns, each satisfying 
the linear differential constraints (\ref{DC}). Now if $\BV$ and $\BW$ are invertible $m\times m$ matrices then
\begin{equation}
  \label{MSCT}
  \BE'=\BE(\Bx)\BV,\quad\BJ'=\BJ(\Bx)\BW 
\end{equation}
also have columns satisfying the same differential constraints.
Thus, for every WSPDI $\CK$ of the form
\[
\CK=\{(\BE,\BJ)\in\CE(\GO)\otimes\bb{R}^{m}\times\CJ(\GO)\otimes\bb{R}^{m}:(\BE,\BJ)\in K\},
\]
where
\[
  K\subset\bb{V}\otimes\bb{R}^{m}\times\bb{V}\otimes\bb{R}^{m},
\]
the ``covariance transformation'' (\ref{MSCT}) maps it to the WSPDI
\begin{equation}
  \label{VKW}
    \CK_{\BV,\BW}=\{(\BE,\BJ)\in\CE(\GO)\otimes\bb{R}^{m}\times\CJ(\GO)\otimes\bb{R}^{m}:(\BE,\BJ)\in
(\BI_{\bb{V}}\otimes\BV)K(\BI_{\bb{V}}\otimes\BW)\}. 
\end{equation}
We call this a WSPDI affiliated with the WSPDI $\CK$.

\section{WSPDIs coming from 2D thermoelectricity}
\label{sec:5}
\setcounter{equation}{0} 
Some of the ERs for 2D thermoelectricity are of general type
considered in section \ref{sec:3}. For example, the exact relation
\begin{equation}
  \label{complexTE}
  \bb{M}(t)=\left\{\SFL=\mat{\BL}{-t\BR_{\perp}}{t\BR_{\perp}}{\BL}\right\}
\end{equation}
corresponds to the universal type from Section~\ref{sec:3.4}, since the
requirement of symmetry of the material tensor $\SFL$ in
(\ref{complexER}) forces the $2\times 2$ blocks of $\SFL$ to have
the same form as in (\ref{complexTE}). Also, Section \ref{sec:3.5} implies the exact relation
\[\bb{M}(a,b,c,d)=\left\{\SFL=\mat{a\BI}{c\BI}{b\BI}{d\BI}\mat{\BL_1}{0}{0}{\BL_2}\mat{a\BI}{b\BI}{c\BI}{d\BI}\right\}
\]
as it is affiliated with the universal type from Section~\ref{sec:3.4}.  As constants can be absorbed into $\SFL_1$ and $\SFL_2$ one is free to take $a=d=1$. 

Besides those in section \ref{sec:3} there are four more types of basic ERs in 2D thermoelectricity. 

To generate the WSPDI we first relax the constraint of positive definiteness of $\SFL$. We write the constitutive
relation, not as $\BJ=\SFL\BE$, but as $\SFJ=\SFL\SFE$, where instead
of thermoelectric fields $\BE$ and $\BJ$, written as $2\times 2$
matrices whose two columns are gradients of the two potentials and
electric and energy fluxes, respectively, we introduce the fields
$\SFE$ and $\SFJ$ which are $4\times 4$ matrices, written in
block-form as
\begin{equation}
  \label{fields}
  \SFE=\mat{\BE_{11}}{\BE_{12}}{\BE_{21}}{\BE_{22}},\quad \SFJ=\mat{\BJ_{11}}{\BJ_{12}}{\BJ_{21}}{\BJ_{22}}. 
\end{equation}
We will see that all of these result from the level
sets of null-Lagrangians or from the universal WSPDI (\ref{Kgen}): no
other types of WSPDIs are produced. 

\subsection{Type I}
\label{sec:5.1}
The Type I exact relations take the form
\[
\bb{M}(\BA)=\{\SFL\in\Sym^{+}(\bb{R}^{2}\oplus\bb{R}^{2}):\SFL(\BA\otimes\BR_{\perp})\SFL=\BA\otimes\BR_{\perp}\}.
\]
The symmetry of $\SFL=\SFJ\SFE^{-1}$ implies that the fields $\SFE$ and $\SFJ$ satisfy
\[
  \SFE^{T}\SFJ=\SFJ^{T}\SFE.
\]
Therefore we can write the defining property of $\bb{M}(\BA)$ as
\[
\SFE^{-T}\SFJ^{T}(\BA\otimes\BR_{\perp})\SFJ\SFE^{-1}=\BA\otimes\BR_{\perp}.
\]
We then rewrite it as
  \begin{equation}
  \label{EJT}
\SFJ^{T}(\BA\otimes\BR_{\perp})\SFJ=\SFE^{T}(\BA\otimes\BR_{\perp})\SFE.
\end{equation}
Equivalently, but without assuming invertibility of $\SFE$, we can
obtain (\ref{EJT}) from
\[
\SFE^{T}\SFL\SFE=(\SFL\SFE)^{T}\SFE. 
\]
To see that this defines a weakly closed subset we denote the the block components of $\SFE$ and $\SFJ$ by $\BE_{ij}$ and
$\BJ_{ij}$, respectively, then we can rewrite the defining property of
$\bb{M}$ as
\[
\CM=\left\{\sum_{i,k}A_{ik}\BJ^{T}_{ij}\BR_{\perp}\BJ_{kl}=
\sum_{i,k}A_{ik}\BE^{T}_{ij}\BR_{\perp}\BE_{kl},\ \SFE^{T}\SFJ=\SFJ^{T}\SFE\right\}.
\]
It is now obvious that $\CM$ is weakly closed, since $\BR_{\perp}\Bj$ is
curl-free for any divergence-free field $\Bj$ and $\BR_{\perp}\Be$ is
divergence-free for any curl-free field $\Be$.

\subsection{Type II}
\label{sec:5.2}
The type II exact relations take the form
\[
\bb{M}=\{\SFL\in\Sym^{+}(\bb{R}^{2}\oplus\bb{R}^{2}):(\SFL-\SFT)(\BA\otimes\BR_{\perp})(\SFL-\SFT)=0\},
\]
where $\SFT$ is the null-Lagrangian 
\[ \SFT=\mat{0}{\BR_\perp}{-\BR_\perp}{0}.\]
We rewrite the defining property of $\bb{M}$ as
\[
(\SFE^{-T}\SFJ^{T}-\SFT)(\BA\otimes\BR_{\perp})(\SFJ\SFE^{-1}-\SFT)=0,
\]
which we rewrite as
\[
(\SFJ^{T}-\SFE^{T}\SFT)(\BA\otimes\BR_{\perp})(\SFJ-\SFT\SFE)=0.
\]
Expanding we obtain
\begin{equation}
  \label{Gstar}
  \SFJ^{T}(\BA\otimes\BR_{\perp})\SFJ+\SFJ^{T}(\BA\BR_{\perp}\otimes\BI_{2})\SFE
+\SFE^{T}(\BR_{\perp}\BA\otimes\BI_{2})\SFJ+\SFE^{T}(\cof(\BA)\otimes\BR_{\perp})\SFE=0.
\end{equation}
Splitting $\SFE$ and $\SFJ$ into block components it is easy to see that for
any $2\times 2$ constant matrices $\BA$, $\BB$, $\BC$ and $\BD$ the set
\[
\CM=\{(\SFE,\SFJ):\SFJ^{T}(\BA\otimes\BR_{\perp})\SFJ+\SFJ^{T}(\BB\otimes\BI_{2})\SFE
+\SFE^{T}(\BC\otimes\BI_{2})\SFJ+\SFE^{T}(\BD\otimes\BR_{\perp})\SFE=0\}
\]
is weakly closed, thus implying that (\ref{Gstar}) is weakly closed.

\subsection{Type III}
\label{sec:5.4}
The Type IIII exact relations take the form
\[
\bb{M}=\left\{\SFL=\mat{\BL}{\BL\BM-\BR_{\perp}}{\BM^{T}\BL+\BR_{\perp}}{\BM^{T}\BL\BM},\ \BL^{T}=\BL\right\}.
\]
where the submanifold is generated as $\BL$ and $\BM$ are varied. 
Introducing fields (\ref{fields}) we get the identities 
\[
\begin{cases}
	\BL\BE_{11}+\BL\BM\BE_{21}-\BR_{\perp}\BE_{21}=\BJ_{11},\\
	\BL\BE_{12}+\BL\BM\BE_{22}-\BR_{\perp}\BE_{22}=\BJ_{12},\\
	\BM^{T}\BL\BE_{11}+\BR_{\perp}\BE_{11}+\BM^{T}\BL\BM\BE_{21}=\BJ_{21},\\
	\BM^{T}\BL\BE_{12}+\BR_{\perp}\BE_{12}+\BM^{T}\BL\BM\BE_{22}=\BJ_{22}.
\end{cases}
\]
We denote
\[
\BJ_{ij}'=\BJ_{ij}-(-1)^{i}\BR_{\perp}\BE_{\bra{i}j},\quad\bra{i}=3-i.
\]
Hence, we obtain
\begin{equation}
	\label{loc}
	\begin{cases}
		\BL\BE_{11}+\BL\BM\BE_{21}=\BJ_{11}',\\
		\BL\BE_{12}+\BL\BM\BE_{22}=\BJ_{12}',\\
		\BM^{T}\BJ_{11}'=\BJ_{21}',\\
		\BM^{T}\BJ_{12}'=\BJ_{22}'.
	\end{cases}
\end{equation}
Suppressing primes in our notation, we eliminate $\BM^{T}=\BJ_{21}\BJ_{11}^{-1}$, and obtain
\[
\begin{cases}
	\BL(\BE_{11}+\BJ_{11}^{-T}\BJ_{21}^{T}\BE_{21})=\BJ_{11},\\
	\BL(\BE_{12}+\BJ_{11}^{-T}\BJ_{21}^{T}\BE_{22})=\BJ_{12},\\
	\BJ_{21}\BJ_{11}^{-1}\BJ_{12}=\BJ_{22}.
\end{cases}
\]
We now eliminate $\BL$:
\[
\BL=\BJ_{11}(\BJ_{11}^{T}\BE_{11}+\BJ_{21}^{T}\BE_{21})^{-1}\BJ_{11}^{T}.
\]
We then obtain (including the symmetry of $\BL$)
\[
\begin{cases}
	\BE_{11}^{T}\BJ_{11}+\BE_{21}^{T}\BJ_{21}=\BJ_{11}^{T}\BE_{11}+\BJ_{21}^{T}\BE_{21},\\
	\BJ_{11}(\BJ_{11}^{T}\BE_{11}+\BJ_{21}^{T}\BE_{21})^{-1}(\BJ_{11}^{T}\BE_{12}+\BJ_{21}^{T}\BE_{22})=\BJ_{12},\\
	\BJ_{21}\BJ_{11}^{-1}\BJ_{12}=\BJ_{22}.
\end{cases}
\]
We can rewrite the middle equation above using the first two equations as
\[
\BE_{11}^{T}\BJ_{12}+\BE_{21}^{T}\BJ_{22}=\BJ_{11}^{T}\BE_{12}+\BJ_{21}^{T}\BE_{22}.
\]
Hence, the titular ER can be written as the WSPDI
\begin{equation}
	\label{MLM}
	\begin{cases}
		\BE_{11}^{T}\BJ_{11}+\BE_{21}^{T}\BJ_{21}=\BJ_{11}^{T}\BE_{11}+\BJ_{21}^{T}\BE_{21},\\
		\BE_{11}^{T}\BJ_{12}+\BE_{21}^{T}\BJ_{22}=\BJ_{11}^{T}\BE_{12}+\BJ_{21}^{T}\BE_{22},\\
		\BJ_{21}\BJ_{11}^{-1}\BJ_{12}=\BJ_{22}.
	\end{cases}
\end{equation}
The first two equations are clearly weakly continuous but the
third is not.  However, we notice that
by defining $\BE_{1}=\BR_{\perp}^{T}\BJ_{11}$, $\BJ_{1}=\BJ_{21}$,
$\BE_{2}=\BR_{\perp}^{T}\BJ_{12}$, and $\BJ_{2}=\BJ_{22}$, the third
equation in (\ref{MLM}) becomes (\ref{Schur}). But then as in Section
\ref{sec:3.2} 
we can see that this equation is a consequence of the inequalities
(\ref{Mabu}). To show that these inequalities follow from the boundedness and coercivity of  $\SFL$ we appeal to the following two lemmas:

\begin{lemma}
  \label{lem:pd}
  $\SFL>0$ \IFF $\BL^{-1}>0$ and $-2\BM\BR_{\perp}>\BL^{-1}$ with all three inequalities holding in the sense of quadratic forms. (Hence the last does not involve the anti-symmetric part $\BM\BR_{\perp}$.)
\end{lemma}
\begin{proof}
  The implication $\SFL>0$ $\thus$ $\BL>0$ is obvious. We then
  minimize the quadratic form
  \[
    Q(\Be_{1},\Be_{2})=\SFL[\Be_{1};\Be_{2}]\cdot [\Be_{1};\Be_{2}]=
    \BL\Be_{1}\cdot\Be_{1}+2(\BL\BM-\BR_{\perp})\Be_{2}\cdot\Be_{1}+\BL\BM\Be_{2}\cdot\BM\Be_{2}
  \]
  with respect to $\Be_{2}$. The minimizer is
  \[
\Be_{1}=-(\BM-\BL^{-1}\BR_{\perp})\Be_{2}
\]
and
  \[
    Q_{*}(\Be_{2})=\min_{\Be_{1}\in\bb{R}^{2}}Q(\Be_{1},\Be_{2})=\BL\BM\Be_{2}\cdot\BM\Be_{2}
  -(\BL\BM-\BR_{\perp})\Be_{2}\cdot(\BM-\BL^{-1}\BR_{\perp})\Be_{2}.
\]
This simplifies to
\[
Q_{*}(\Be_{2})=(2\BR_{\perp}^{T}\BM-\BR_{\perp}^{T}\BL^{-1}\BR_{\perp})\Be_{2}\cdot\Be_{2}.
\]
The lemma follows.
\end{proof}
\begin{lemma}
  \label{lem:M}
  Let $\BGL=\BM\BR_{\perp}^{T}$. If $\SFL\in\CM(\Ga,\Gb)$, then
  $\BL\in\CM(\Ga,\Gb)$ and
  $\BGL\in\CM(\Ga',\Gb')$, where
  \[
\Ga'=\nth{2\Gb},\quad\Gb'=\frac{\Ga}{2\Gb^{2}}.
  \]
\end{lemma}
\begin{proof}
  It is obvious that if $\SFL\in\CM(\Ga,\Gb)$, then
  $\BL\in\CM(\Ga,\Gb)$. By Lemma~\ref{lem:pd}
  \[
\BGL\Bu\cdot\Bu>\hf\BL^{-1}\Bu\cdot\Bu\ge\frac{|\Bu|^{2}}{2\Gb}.
\]
In particular, $\BGL$ is positive definite in the sense of quadratic forms.
Since $\SFL$ is self-adjoint, $\SFL\in\CM(\Ga,\Gb)$ implies that
\[
\SFL[\Be_{1};\Be_{2}]\cdot [\Be_{1};\Be_{2}]\le\Gb(|\Be_{1}|^{2}+|\Be_{2}|^{2}).
\]
Choosing $\Be_{1}=0$ in the inequality above we obtain
\[
\BL\BM\Be_{2}\cdot\BM\Be_{2}\le\Gb|\Be_{2}|^{2},\quad\forall\Be_{2}\in\bb{R}^{2}.
\]
Using $\Be_{2}=\BR_{\perp}^{T}\Bu$ we obtain
\[
\BL\BGL\Bu\cdot\BGL\Bu\le\Gb|\Bu|^{2}.
\]
Now, using $\Bu=\BGL^{-1}\Bv$ we get the bound
\[
|\BGL^{-1}\Bv|^{2}\ge\nth{\Gb}\BL\Bv\cdot\Bv\ge\frac{\Ga}{\Gb}|\Bv|^{2}.
\]
Thus,
\[
  \BGL^{-1}\Bv\cdot\Bv=\BGL(\BGL^{-1}\Bv)\cdot\BGL^{-1}\Bv>\frac{|\BGL^{-1}\Bv|^{2}}{2\Gb}\ge
  \frac{\Ga}{2\Gb^{2}}|\Bv|^{2}.
\]
\end{proof}

With these lemmas in hand we write the last two equations in
(\ref{loc}) as
\begin{equation}
  \label{Lpr}
  \BR_{\perp}^{T}\BGL^{T}\BR_{\perp}\BE_{1}=\BJ_{1},\quad \BR_{\perp}^{T}\BGL^{T}\BR_{\perp}\BE_{2}=\BJ_{2}. 
\end{equation}
We note that since $\BGL\in\CM(\Ga',\Gb')$, according to
Lemma~\ref{lem:M}, then
$\BGL'=\BR_{\perp}^{T}\BGL^{T}\BR_{\perp}\in\CM(\Ga',\Gb')$. But then
for any $\Bu\in\bb{R}^{2}$ and $\Bv\in\bb{R}^{k}$,
\[
(\BJ_{1}\Bu+\BJ_{2}\Bv)\cdot(\BE_{1}\Bu+\BE_{2}\Bv)=\BGL'(\BE_{1}\Bu+\BE_{2}\Bv)\cdot(\BE_{1}\Bu+\BE_{2}\Bv)\ge\Ga'|\BE_{1}\Bu+\BE_{2}\Bv|^{2},
\]
and similarly,
\[
(\BJ_{1}\Bu+\BJ_{2}\Bv)\cdot(\BE_{1}\Bu+\BE_{2}\Bv)=(\BGL')^{-1}(\BJ_{1}\Bu+\BJ_{2}\Bv)\cdot(\BJ_{1}\Bu+\BJ_{2}\Bv)\ge(\Gb')^{-1}|\BJ_{1}\Bu+\BJ_{2}\Bv|^{2}.
\]
This shows that $\BE=[\BE_{1},\BE_{2}]$ and $\BJ=[\BJ_{1},\BJ_{2}]$
satisfy inequalities (\ref{Mabu}). Thus, if the weak limit of a
sequence $\BJ_{11}^{n}$ is invertible, then the third equation in
(\ref{MLM}) will hold for the weak limits of sequences $\BJ_{ij}^{n}$.

\subsection{Type IV}
\label{sec:5.5}
The Type IV exact relations take the same form as the type III ones but with the added constraint that  $\BM^{2}=-\BI_{2}$. Using the notation
\[
\BGL=\BM\BR_{\perp}^{T}
\]
we observe that $\det\BGL^{2}=\det\BM^{2}=1$. Then since $\BGL>0$ it follows that $\det\BGL=1$.\footnote{For a symmetric matrix $A>0$ and a skew-symmetric
  matrix $S$, consider $f(t)=\det(A+tS)=\det(A)\det(I+tA^{-1/2}SA^{-1/2})>0$,
  since $A^{-1/2}SA^{-1/2}$ is a skew-symmetric matrix, whose eigenvalues all
  lie on the imaginary axis. Thus $f(t)$ never changes sign and
  $f(0)=\det(A)>0$.} Then
\[
\BM^{2}=\BGL\BR_{\perp}\BGL\BR_{\perp}=-\BGL\cof(\BGL)=-\BGL\BGL^{-T}.
\]
So, $\BM^{2}=-\BI_{2}$ is equivalent to $\BGL=\BGL^{T}$ and
$\det\BGL=1$. We have already seen that the last two equations in
(\ref{loc}) can be written as (\ref{Lpr}), or in our notations, as $\BGL'\BE_{1}=\BJ_{1}$ and 
$\BGL'\BE_{2}=\BJ_{2}$. Since $\BGL'=\cof(\BGL^{T})$ is also a symmetric matrix we
have as in (\ref{symL})
\begin{equation}
  \label{symLambda}
  \BJ_{11}^{T}\BR_{\perp}\BJ_{21}=\BJ_{21}^{T}\BR_{\perp}^{T}\BJ_{11},\quad \BJ_{12}^{T}\BR_{\perp}\BJ_{22}=\BJ_{22}^{T}\BR_{\perp}^{T}\BJ_{12}, 
\end{equation}
while $\det\BGL=1$ can be written
\begin{equation}
  \label{detLambda}
    \det(\BR_{\perp}^{T}\BJ_{11})=\det(\BR_{\perp}\BJ_{21}),\quad \det(\BR_{\perp}^{T}\BJ_{12})=\det(\BR_{\perp}\BJ_{22}).
\end{equation}
Hence, the titular exact relation corresponds to a differential
inclusion given by the first two equations in (\ref{MLM}) combined
with (\ref{symLambda}), (\ref{detLambda}), all of which are weakly
continuous. We note that the relation $\BM^{2}=-\BI_{2}$ can also be
written as
\[
(\BM^{T})^{2}=\BJ_{21}\BJ_{11}^{-1}\BJ_{21}\BJ_{11}^{-1}=-\BI_{2}.
\]
This is easily seen to be equivalent to the vanishing of the Schur
complement $-\BJ_{11}-\BJ_{21}\BJ_{11}^{-1}\BJ_{21}$ of
\[
\Tld{\SFJ}=\mat{\BJ_{11}}{\BJ_{21}}{\BJ_{21}}{-\BJ_{11}}.
\]
Even though generally such equalities do not form a WSPDI without additional inequalities we have shown that the equalities  can also be rewritten as (\ref{symLambda}),
(\ref{detLambda}), which are weakly continuous. Thus, in this case, we
obtain a weakly stable algebraic variety without imposing any
inequality constraints.

\section{A nontrivial WSPDI coming from an ER for elasticity}
\label{sec:4}
In this section we examine the WSPDI corresponding to one particular
exact relation in $d$-dimensional elasticity, where the determination
of the set $K_{\Ga,\Gb}^{\bb{M}}$ from Theorem~\ref{th:ER2WSPDI} is
more challenging than in the case of exact relations for 2D
thermoelectricity considered is Section~\ref{sec:5}.
Specifically, we consider the exact relation
\begin{equation}
  \label{RPNER}
  \bb{M}=\{\SFC=\tns{\Bc}+\mu_{0} T\in\Sym^{+}(\Sym(\bb{R}^{d}))\}, 
\end{equation}
where 
\[
T\BGve=\BGve-(\Trc\BGve)\BI_{d},
\]
and $\Bc\in\Sym(\bb{R}^{d})$ is determined up to a sign, and is
fixed uniquely by $\SFC$ by requiring that
$\Trc\Bc>0$.\footnote{We will see that $\SFC>0$ implies that all
  eigenvalues of $\Bc$ must be of the same sign.}

We call the exact relation (\ref{RPNER}) ``Rank-one plus a
null-Lagrangian'' or RPN, even though, technically the quadratic form
$\av{T\BGve,\BGve}$ is not a null-Lagrangian on symmetrized
gradients. However, it is a null-Lagrangian on symmetric
matrix-fields $\BGve(\Bx)$ that are gradients.

\subsection{The exact relation and associated differential inclusion equalities}
\label{sec:4.1}

To obtain the corresponding WSPDI we eliminate $\Bc$ from the relations
\begin{equation}
  \label{cr}
\BGs_{1}=\av{\BGve_{1},\Bc}\Bc+\mu_{0}T\BGve_{1},\quad\BGs_{2}=\av{\BGve_{2},\Bc}\Bc+\mu_{0}T\BGve_{2}. 
\end{equation}
We can easily solve the first equation for $\Bc$:
\begin{equation}
  \label{c}
  \Bc=\frac{\BGs_{1}-\mu_{0}T\BGve_{1}}{\av{\BGve_{1},\Bc}}. 
\end{equation}
Taking the inner product with $\BGve_{1}$ we obtain
\begin{equation}
  \label{ec}
  \av{\BGve_{1},\Bc}^{2}=\av{\BGs_{1},\BGve_{1}}-\mu_{0}\av{T\BGve_{1},\BGve_{1}}, 
\end{equation}
and in particular, we must demand that
\begin{equation}
  \label{eqineq}
  \av{\BGs_{1},\BGve_{1}}\ge\mu_{0}\av{T\BGve_{1},\BGve_{1}}. 
\end{equation}
Therefore, if $\av{\BGve_{1},\Bc}\not=0$, then
\begin{equation}
  \label{RPNse}
  \BGs_{2}=(\av{\BGs_{1},\BGve_{2}}-\mu_{0}\av{T\BGve_{1},\BGve_{2}})\frac{\BGs_{1}-\mu_{0}T\BGve_{1}}{\av{\BGve_{1},\Bc}^{2}}+\mu_{0}T\BGve_{2}
\end{equation}
and after multiplying by the denominator this becomes a system of
cubic polynomial equations placing $\BGve_{i}$, $\BGs_{i}$, $i=1,2$ on
the algebraic variety
\begin{equation}
  \label{RPN}
  (\BGs_{2}-\mu_{0}T\BGve_{2})(\av{\BGs_{1},\BGve_{1}}-\mu_{0}\av{T\BGve_{1},\BGve_{1}})=(\BGs_{1}-\mu_{0}T\BGve_{1}) (\av{\BGs_{1},\BGve_{2}}-\mu_{0}\av{T\BGve_{1},\BGve_{2}}).
\end{equation}
The main difference between the set of fields $\BGve_{i}$, $\BGs_{i}$,
$i=1,2$ satisfying (\ref{cr}) and (\ref{RPN}) are the fields
satisfying $\av{\BGs_{1},\BGve_{1}}=\mu_{0}\av{T\BGve_{1},\BGve_{1}}$
and $\av{\BGs_{1},\BGve_{2}}=\mu_{0}\av{T\BGve_{1},\BGve_{2}}$, so
that (\ref{RPN}) places no constraints on $\BGs_{2}$, or the fields satisfying
$\BGs_{1}=\mu_{0}T\BGve_{1}$, whereby (\ref{RPN}) places no
constraints on both $\BGve_{2}$ and $\BGs_{2}$. We mitigate this by
adding an additional equation, sometimes referred to as Betti relation \cite{bett1872}
\begin{equation}
    \label{Betti}
    \av{\BGs_{1},\BGve_{2}}=\av{\BGs_{2},\BGve_{1}},
  \end{equation}
that holds whenever $\BGs_{1}=\SFC\BGve_{1}$ and
$\BGs_{2}=\SFC\BGve_{2}$ with some
$\SFC\in\Sym(\Sym(\bb{R}^{d}))$. However, even with the addition of
(\ref{Betti}) the connection between (\ref{RPN}), (\ref{Betti}) and the ER
(\ref{RPNER}) is partially broken, since these equations do not imply
that there exists a symmetric $d\times d$ matrix $\Bc$, such that (\ref{cr}) holds. In fact, 
we will show in Section~\ref{sec:4.2} that the entire algebraic
variety (\ref{RPN}), (\ref{Betti}) is not a WSPDI. Nonetheless, we
will also show that once we supplement equations (\ref{RPN}), (\ref{Betti}) with inequalities that are
implied by the boundedness and coercivity of $\SFC$, we will obtain a
WSPDI. These inequalities will be made explicit in Section~\ref{sec:4.3}.

\subsection{Counterexamples showing the necessity of inequalities for this WSPDI}
\label{sec:4.2}
Let us first show that the differential inclusion (\ref{RPN}), (\ref{Betti}) by itself without the
inequality constraints is not weakly stable, in three dimensions (3D). To this end
we choose constant symmetric $2\times 2$ matrices $\BGve_{1}$,
$\BGve_{2}$, $\Bc_{+}$, $\Bc_{-}$, such that
\begin{equation}
  \label{3Dreq}
  \av{\Bc_{+},\BGve_{1}}\av{\Bc_{-},\BGve_{2}}\not=\av{\Bc_{+},\BGve_{2}}\av{\Bc_{-},\BGve_{1}},
\end{equation}
which implies that $\Bc_{+}$, $\Bc_{-}$ are linearly independent.
For example, $\Bc_{+}=\tns{\Be_{1}}$, $\Bc_{-}=\tns{\Be_{2}}$ and $\Gve_{1}^{(11)}\Gve_{2}^{(22)}\not=\Gve_{2}^{(11)}\Gve_{1}^{(22)}$.
For a symmetric $2\times 2$ matrix $\BM$, let $\hat{\BM}$ denote the
$3\times 3$ matrix, whose upper left $2\times 2$ submatrix is $\BM$
and whose third row and third column are zero. Let
\[
\hat{\Bc}(z)=
\begin{cases}
 \hat{\Bc}_{+},&0<z<1/2,\\
 \hat{\Bc}_{-},&1/2<z<1,
\end{cases}
\]
extended to $\bb{R}$ as a 1-periodic function.
Then we define
\[
\SFC_{n}(x_3)=\tns{\hat{\Bc}(nx_3)}+\mu_{0}T,\quad\BGs_{i}^{n}(x_3)=\SFC_{n}(x_3)\hat{\BGve}_{i},\quad i=1,2.
\]
This immediately implies that the fields $\hat{\BGve}_{i}$, $\BGs_{i}^{n}$, $i=1,2$
satisfy (\ref{Betti}). Obviously, the constant fields  $\hat{\BGve}_{i}$, $i=1,2$ are
strains. The stress fields $\BGs_{i}^{(n)}(x_3)$, $i=1,2$ are
divergence-free, \IFF $\BGs_{i}^{+}\Be_{3}=\BGs_{i}^{-}\Be_{3}$,
where
\[
\BGs_{i}^{\pm}=\av{\hat{\Bc}_{\pm},\hat{\BGve}_{i}}\hat{\Bc}_{\pm}+\mu_{0}T\hat{\BGve}_{i},\quad i=1,2.
\]
By our construction $\BGs_{i}^{+}\Be_{3}=\BGs_{i}^{-}\Be_{3}=-\mu_{0}(\Trc\BGve_{i})\Be_{3}$.
By the Riemann-Lebesgue lemma their weak limits $\BGs_{i}^{*}$ are the
averages:
\[
  \BGs_{i}^{*}=\hf(\av{\Bc_{+},\BGve_{i}}\hat{\Bc}_{+}+\av{\Bc_{-},\BGve_{i}}\hat{\Bc}_{-})+\mu_{0}T\hat{\BGve}_{i}.
\]

It remains to check that equation (\ref{RPN}) for the weak limits
$\BGs_{i}^{*}$ is not satisfied
\begin{multline*}
    (\BGs^{*}_{2}-\mu_{0}T\hat{\BGve}_{2})(\av{\BGs^{*}_{1},\hat{\BGve}_{1}}-\mu_{0}\av{T\hat{\BGve}_{1},\hat{\BGve}_{1}})=\\
\nth{4}(\av{\Bc_{+},\BGve_{1}}^{2}+\av{\Bc_{-},\BGve_{1}}^{2})
(\av{\Bc_{+},\BGve_{2}}\hat{\Bc}_{+}+\av{\Bc_{-},\BGve_{2}}\hat{\Bc}_{-}). 
\end{multline*}
\begin{multline*}
  (\BGs^{*}_{1}-\mu_{0}T\hat{\BGve}_{1})(\av{\BGs^{*}_{1},\hat{\BGve}_{2}}-\mu_{0}\av{T\hat{\BGve}_{1},\hat{\BGve}_{2}})=\\
\nth{4}(\av{\Bc_{+},\BGve_{2}}\av{\Bc_{+},\BGve_{1}}+\av{\Bc_{-},\BGve_{2}}\av{\Bc_{-},\BGve_{1}})
(\av{\Bc_{+},\BGve_{1}}\hat{\Bc}_{+}+\av{\Bc_{-},\BGve_{1}}\hat{\Bc}_{-}). 
\end{multline*}
Since $\Bc_{+}$ and $\Bc_{-}$ are linearly independent, due to our
assumptions, equality (\ref{RPN}) can hold only if the coefficients at
$\hat{\Bc}_{+}$ and $\hat{\Bc}_{-}$ are equal. As is easy to see they
are equal \IFF
\[
\av{\Bc_{+},\BGve_{1}}\av{\Bc_{-},\BGve_{2}}=\av{\Bc_{+},\BGve_{2}}\av{\Bc_{-},\BGve_{1}},
\]
which is not true, by assumption. This simple argument does not work
in two dimensions (2D). 
To construct an example in 2D we set $\BGve_{2}=0$ for
simplicity. Then the differential inclusion (\ref{RPN}), (\ref{Betti}) becomes
\begin{equation}
  \label{RPN0}
  \BGs_{2}(\av{\BGs_{1},\BGve_{1}}-\mu_{0}\av{T\BGve_{1},\BGve_{1}})=0,\quad\av{\BGs_{2},\BGve_{1}}=0.
\end{equation}
Our example will be a simple laminate \mc, whereby each of the three
fields $\BGs_{1}$, $\BGs_{2}$ and $\BGve_{1}$ will be functions of $x_1$
and will be taking two distinct values, signified by $\pm$ subscripts, on alternating vertical layers of the same width in the $(x_1, x_2)$-plane. The sequence of symmetric divergence-free
fields $\BGs_{2}^{n}(x_1)$ will take values $0$ and $\tns{\Be_{2}}$. The other fields take alternating values
\[
\BGs^{(n)}_{1}(x_1)\in
\left\{\mat{s_{1}}{s_{2}}{s_{2}}{s_{-}}, \mat{s_{1}}{s_{2}}{s_{2}}{s_{+}} \right\},
\]
\[
\BGve_{1}^{(n)}(x_1)\in
\left\{\mat{e_{1}^{-}}{e_{2}^{-}}{e^{-}_{2}}{0}, 
  \mat{ e_{1}^{+}}{e_{2}^{+}}{e_{2}^{+}}{0} \right\}.
\]
\vskip5mm
Equation (\ref{Betti}) is then satisfied, while in order for (\ref{RPN0}) to hold we must have
\begin{equation}
  \label{2Dreq}
  \av{\BGs_{1},\BGve_{1}}-\mu_{0}\av{T\BGve_{1},\BGve_{1}}=0
\end{equation}
in the phase ``+'', where $\BGs_{2}=\tns{\Be_{2}}$. Equation
(\ref{2Dreq}) becomes
\begin{equation}
  \label{algvar}
  s_{1}e_{1}^{+}+2s_{2}e_{2}^{+}-2\mu_{0}(e_{2}^{+})^{2}=0.
\end{equation}
Suppose that the numbers $e_{1}^{+}$, $e_{2}^{+}$, $s_{1}$
and $s_{2}$ are chosen such that (\ref{algvar}) holds. There are no
restrictions on the numbers $e_{1}^{-}$, $e_{2}^{-}$ and $s_{-}$. The
formulas above imply that $\BGs_{1}^{(n)}(x_1)$ is a sequence of
divergence-free fields, while $\BGve_{1}^{(n)}(x_1)$ is a sequence of
symmetrized gradients (strains). It is evident that the fields
$\BGs_{1}^{(n)}(x_1)$, $\BGs^{(n)}_{2}$ and $\BGve^{(n)}_{1}(x_1)$
satisfy (\ref{RPN0}). Their weak limits are
\[
  \BGs_{2}^{(n)}\weak\hf\mat{0}{0}{0}{1},\quad \BGs^{(n)}_{1}\weak
  \mat{s_{1}}{s_{2}}{s_{2}}{\lump{s}},\quad \BGve^{(n)}_{1}\weak
  \mat{\lump{e_{1}}}{\lump{e_{2}}}{\lump{e_{2}}}{0},
\]
where
\[
  \lump{s}=\frac{s_{1}+s_{2}}{2}.
\]
As we are free to choose the numbers $e_{1}^{-}$, $e_{2}^{-}$, we can select them 
such that (\ref{2Dreq}) fails:
\[
  s_{1}\lump{e_{1}}+2 s_{2}\lump{e_{2}}-2\mu_{0}\lump{e_{2}}^{2}\not=0,
\]
thus providing a  counterexample showing that (\ref{RPN}), (\ref{Betti})  is not weakly stable in two dimensions.

It is interesting to note that if we set $\BGve_{1}=0$ in (\ref{RPN})
we will actually obtain a weakly stable differential inclusion
\begin{equation}
  \label{RPNw}
  \BGs_{1}\av{\BGs_{1},\BGve_{1}}=0.
\end{equation}
Indeed, taking the inner product with $\BGve_{1}$ we see that whenever
$(\BGs_{1},\BGve_{1})$ belong to the differential inclusion
(\ref{RPNw}) we must have
\begin{equation}
  \label{RPNcc}
  \av{\BGs_{1},\BGve_{1}}=0. 
\end{equation}
 Conversely,
any pair $(\BGs_{1},\BGve_{1})$, satisfying (\ref{RPNcc}) satisfies
(\ref{RPNw}). Thus, (\ref{RPNw}) is equivalent to (\ref{RPNcc}), which
is a WSPDI, due to the compensated compactness Theorem~\ref{th:cc}.

\subsection{Differential inclusion inequalities}
\label{sec:4.3}
In view of the counterexamples in Section~\ref{sec:4.2}, our goal is
to specify the inequalities making the part of the algebraic variety
(\ref{RPN}), (\ref{Betti}) weakly closed. The goal of this section is therefore to
give an explicit description of the set
\begin{equation}
  \label{Kinfdef}
  K_{\infty}=\bigcup_{0<\Ga<\mu_{0}<\Gb}K^{\bb{M}}_{\Ga,\Gb},
\end{equation}
as well as the sets $K^{\bb{M}}_{\Ga,\Gb}$ of two
strain-stress pairs $(\BGve_{1}, \BGs_{1})$, $(\BGve_{2}, \BGs_{2})$, such that
there exists $\SFC\in\bb{M}\cap\CM(\Ga,\Gb)$, satisfying $\BGs_{1}=\SFC\BGve_{1}$ and
$\BGs_{2}=\SFC\BGve_{2}$, where $\bb{M}$ is given by (\ref{RPNER}). 

\begin{theorem}
  \label{th:RPNmain0}
Let $\bb{V}\subset\bb{R}^{2\times 2}\otimes\Sym(\bb{R}^{d})$ be the
algebraic variety (\ref{RPN}), (\ref{Betti}).
The set $K_{\infty}\subset\bb{V}$, given by (\ref{Kinfdef}) that has the following structure
\[
K_{\infty}=K_{12}\cup K_{1}\cup K_{10}\cup K_{2}\cup K_{20}\cup K_{00}\cup\left\{\mat{0}{0}{0}{0}\right\}.
\]
\[
  K_{12}=\left\{\bb{F}=\mat{\BGve_{1}}{\BGve_{2}}{\BGs_{1}}{\BGs_{2}}\in \bb{V}:
    \text{(\ref{ineqinf1}) and (\ref{ineqinf2}) hold}\right\},
\]
where
\begin{equation}
  \label{ineqinf1}
  \mu_{0}\av{\BGs_{1},\BGve_{1}}>\av{T^{-1}\BGs_{1},\BGs_{1}},\quad
  \av{\BGs_{1},\BGve_{1}}>\mu_{0}\av{T\BGve_{1},\BGve_{1}}
\end{equation}
\begin{equation}
  \label{ineqinf2}
  \mu_{0}\av{\BGs_{2},\BGve_{2}}>\av{T^{-1}\BGs_{2},\BGs_{2}},\quad
  \av{\BGs_{2},\BGve_{2}}>\mu_{0}\av{T\BGve_{2},\BGve_{2}}.
\end{equation}
\[
  K_{1}=\left\{\bb{F}=\mat{\BGve_{1}}{\BGve_{2}}{\BGs_{1}}{\mu_{0}T\BGve_{2}}\in\bb{V}: |\Trc\BGve_{2}|<|\BGve_{2}|
    \text{ and (\ref{ineqinf1}) holds}\right\},
\]
\[
K_{10}=\left\{\bb{F}=\mat{\BGve_{1}}{0}{\BGs_{1}}{0}:\text{(\ref{ineqinf1}) holds}\right\}.
\]
\[
  K_{2}=\left\{\bb{F}=\mat{\BGve_{1}}{\BGve_{2}}{\mu_{0}T\BGve_{1}}{\BGs_{2}}\in\bb{V}:|\Trc\BGve_{1}|<|\BGve_{1}|
    \text{ and (\ref{ineqinf2}) holds}\right\},
\]
\[
K_{20}=\left\{\bb{F}=\mat{0}{\BGve_{2}}{0}{\BGs_{2}}:\text{(\ref{ineqinf2}) holds}\right\}.
\]
\[
  K_{00}=\left\{\bb{F}=\mat{\BGve_{1}}{\BGve_{2}}{\mu_{0}T\BGve_{1}}{\mu_{0}T\BGve_{2}}:
|\Trc\BGve_{1}|<|\BGve_{1}|,\ i=1,2,   \text{and (\ref{ineqinf00}) holds}\right\},
\]
where
\begin{equation}
  \label{ineqinf00}
|\BGve_{1}\Trc\BGve_{2}-\BGve_{2}\Trc\BGve_{1}|^{2}<
  |\BGve_{1}|^{2}|\BGve_{2}|^{2}-\av{\BGve_{1},\BGve_{2}}^{2}.
\end{equation}
\end{theorem}
The long description of the set $K_{\infty}$ in
Theorem~\ref{th:RPNmain0} belies its simpler structure: $K_{\infty}$
consists of the relatively open subset $K_{12}$ of the algebraic
variety $\bb{V}$ with a certain proper subset of its boundary. This
subset of $\Md K_{12}$ consists of two relatively open ``faces''
$K_{1}$ and $K_{2}$ with certain proper subsets of their
boundaries. These subsets of $\Md K_{1}$ and $\Md K_{2}$ consist of
relatively open respective ``edges'' $K_{10}\subset\Md K_{1}$ and
$K_{20}\subset\Md K_{2}$, as well as their common relatively open
``edge'' $K_{00}\subset\Md K_{1}\cap\Md K_{2}$, together with the
common ``vertex'' $Z=\mat{0}{0}{0}{0}$ of all three ``edges''
$K_{10}$, $K_{20}$, and $K_{00}$. We note that the vertex $Z$ and all
block-matrices of the form $K_{10}$, $K_{20}$ and $K_{00}$ satisfy
both (\ref{RPN}) and (\ref{Betti}), i.e., belong to $\bb{V}$,
automatically. The block-matrices of the form $K_{2}$ satisfy
(\ref{RPN}) automatically, while the block-matrices of the form
$K_{1}$ satisfy (\ref{RPN}) as long as they satisfy (\ref{Betti}).

\begin{theorem}
  \label{th:RPNmain}
  Let
  \begin{equation}
  \label{RPNinf}
  \CK_{\infty}=\left\{\bb{F}=\mat{\BGve_{1}}{\BGve_{2}}{\BGs_{1}}{\BGs_{2}}:\BGve_{i}=e(\Bu_{i}),\
\Div\BGs_{i}=0, i=1,2,\ \bb{F}\in K_{\infty}\right\}.
\end{equation}
Then $\CK_{\infty}$ is a WSPDI in the following generalized sense every weakly convergent in
$L^{2}$ sequence $\bb{F}_{n}(\Bx)$ that is contained in a compact
subset of $K_{\infty}$ will have a weak limit $\bb{F}(\Bx)\in K_{\infty}$.
 \end{theorem}
This theorem follows from the explicit description of the set of
fields $\bb{F}$ satisfying (\ref{cr}), where $\SFC$, given by
(\ref{RPNER}) lies in $\CM(\Ga,\Gb)$. Later (Theorem~\ref{th:RPNPDI}) we will see that for each $\Ga$ and $\Gb$ there are WSPDIs $\CK_{\Ga,\Gb}$
that are WSPDIs in the original stronger sense of Definition~\ref{def:WSPDI}. $\CK_{\infty}$ is obtained from
$\CK_{\Ga,\Gb}$ by letting $\Ga\to 0$ and $\Gb\to\infty$.

The following theorems delineate
the steps undertaken to obtain such an explicit description. The proofs
of these theorems are placed in Appendix~\ref{app:RPN}.
Our first theorem states the explicit constraints on $\Bc\in\Sym(\bb{R}^{d})$,
such $\tns{\Bc}+\mu_{0}T\in\CM(\Ga,\Gb)$.
\begin{theorem}
  \label{th:MDab}
  \[
\SFC=\tns{\Bc}+\mu_{0}T\in\CM(\Ga,\Gb),\quad\Trc\Bc\ge 0
\]
\IFF $\Ga\le\mu_{0}\le\Gb$ and $\Bc\in \GD_{\Ga,\Gb}$, where
\[
  \GD_{\Ga,\Gb}=\{\Bc\in\Sym(\bb{R}^{d}):q_{\frac{\mu_{0}}{\Gth_{\Ga}}}(\Bc)\le\Ga-\mu_{0},\
  q_{\frac{\mu_{0}}{\Gth_{\Gb}}}(\Bc)\le\Gb-\mu_{0},\ \Trc\Bc>0\}.
\]
Here
\[
q_{a}(\Bc)=|\Bc|^{2}-a(\Trc\Bc)^{2},
\]
and
\begin{equation}
  \label{thetab}
  \Gth_{\Ga}=\Ga+\mu_{0}(d-1),\quad \Gth_{\Gb}=\Gb+\mu_{0}(d-1). 
\end{equation}
Moreover, $\GD_{\Ga,\Gb}$ is a compact and convex subset of
$\Sym^{+}(\bb{R}^{d})$ with non-empty interior, provided
\begin{equation}
  \label{muineq}
  \Ga<\mu_{0}<\Gb.
\end{equation}
\end{theorem}

From now on we assume that inequalities (\ref{muineq}) are
satisfied. We note that the sets $\GD_{\Ga,\Gb}$ are increasing as
$\Ga\downarrow 0$ and $\Gb\uparrow\infty$. The union of these sets is
\[
\GD_{\infty}=\left\{\Bc\in\Sym(\bb{R})^{d}:\Trc\Bc>0: |\Bc|^{2}<\frac{(\Trc\Bc)^{2}}{d-1}-\mu_{0}\right\}.
\]

We now follow our procedure to eliminate $\Bc$ from constitutive laws (\ref{cr}).
From (\ref{c}) and (\ref{ec}) we obtain
\begin{equation}
  \label{csol}
  \Bc=\frac{\BGs_{1}-\mu_{0}T\BGve_{1}}{\sqrt{\av{\BGs_{1},\BGve_{1}}-\mu_{0}\av{T\BGve_{1},\BGve_{1}}}},
\end{equation}
assuming that inequality (\ref{eqineq}) is strict:
\begin{equation}
  \label{ineq}
 \av{\BGs_{1},\BGve_{1}}>\mu_{0}\av{T\BGve_{1},\BGve_{1}}.  
\end{equation}
Our next theorem gives the inequalities on symmetric $d\times d$ matrices
$\BGve$, $\BGs$, such that $\Bc$, given by (\ref{csol}) lies
in $\GD_{\Ga,\Gb}$.
\begin{theorem}
  \label{th:Pab}
Suppose that $\BGve,\BGs\in\Sym(\bb{R}^{d})$ are such that
inequality (\ref{ineq}) is satisfied. Then $\Bc$, given by (\ref{csol}) lies
in $\GD_{\Ga,\Gb}$, \IFF
\begin{equation}
  \label{Pab}
  \begin{cases}
 \Ga\av{\BM,\BGve}\ge\rho(\Ga)(\Trc\BM)^{2}+\av{\BM,T^{-1}\BGs},\\
   \Gb\av{\BM,\BGve}\ge\rho(\Gb)(\Trc\BM)^{2}+\av{\BM,T^{-1}\BGs}, 
  \end{cases}
\end{equation}
where $\BM=\BGs-\mu_{0}T\BGve$, and where
\[
\rho(\Ga)=\frac{\Ga}{(d-1)\Gth_{\Ga}},\quad \rho(\Gb)=\frac{\Gb}{(d-1)\Gth_{\Gb}}.
\]
\end{theorem}
Let
\begin{equation}
  \label{Pdef}
  P_{\Ga,\Gb}=\{(\BGve,\BGs)\in\Sym(\bb{R}^{d})\times\Sym(\bb{R}^{d}):
  \text{(\ref{ineq}), (\ref{Pab}) hold}\}.
\end{equation}
The next theorem describes the closure of $P_{\Ga,\Gb}$ in $\Sym(\bb{R}^{d})\times\Sym(\bb{R}^{d})$.
\begin{theorem}
  \label{th:Pabar}
  $(\BGve,\BGs)\in\bra{P_{\Ga,\Gb}}\setminus P_{\Ga,\Gb}$ \IFF $\BGs=\mu_{0}T\BGve$ and
\begin{equation}
  \label{Pbar}
 (\Trc\BGve)^{2}\le\frac{(\Gb-\mu_{0})(\mu_{0}-\Ga)|\BGve|^{2}}{\mu_{0}(\Ga+\Gb+(d-2)\mu_{0})}.
\end{equation}
Moreover, there exists $\Bc\in\GD_{\Ga,\Gb}$, such that
\begin{equation}
  \label{cr1}
    \BGs=(\tns{\Bc}+\mu_{0}T)\BGve
\end{equation}
\IFF $(\BGve,\BGs)\in\bra{P_{\Ga,\Gb}}$.
\end{theorem}
Combining Theorem~\ref{th:Pabar} with Theorem~\ref{th:ER2WSPDI} we
obtain a WSPDI $\CK_{\Ga,\Gb}^{\bb{M}}$ corresponding to the exact
relation (\ref{RPNER}):
\begin{equation}
  \label{RPNWSPDI}
\CK_{\Ga,\Gb}^{\bb{M}}=\{(\BGve(\Bx),\BGs(\Bx))\in\bra{P_{\Ga,\Gb}}:\BGve=e(\Bu),\ \Div\BGs=0\}.
\end{equation}
We note that the quadratic forms $\av{Te(\Bu),e(\Bu)}$ and
$\av{T^{-1}\BGs,\BGs}$ are weakly lower semicontinuous, because they
are nonnegative on the wave cones 
$\GL_{\CE}=\{\Bu\otimes\BGx+\BGx\otimes\Bu:\Bu,\BGx\in\bb{R}^{d}\}$ and
$\GL_{\CJ}=\{\BGs\in\Sym(\bb{R}^{d}):\BGs\BGx=0\}$,
respectively (see \cite[Theorem~4.5]{gura22}). It follows that inequalities (\ref{eqineq}) and
(\ref{Pab}) are weakly stable. That means that
\begin{equation}
  \label{RPNrel}
\CK_{\Ga,\Gb}'=\{(\BGve(\Bx),\BGs(\Bx)): \text{(\ref{eqineq}), (\ref{Pab}) hold},\ \BGve=e(\Bu),\ \Div\BGs=0\}  
\end{equation}
is a WSPDI. For the same reason the closure of the union of
$\CK_{\Ga,\Gb}'$ defined by the inequalities
\begin{equation}
  \label{PUinf}
  \mu_{0}\av{\BGs,\BGve}\ge\av{T^{-1}\BGs,\BGs},\quad
  \av{\BGs,\BGve}\ge\mu_{0}\av{T\BGve,\BGve}
\end{equation}
will also be weakly stable, i.e.,
\begin{equation}
  \label{RPNrelinf}
\CK_{\infty}'=\{(\BGve(\Bx),\BGs(\Bx)): \text{(\ref{PUinf}) holds},\ \BGve=e(\Bu),\ \Div\BGs=0\}  
\end{equation}
is a WSPDI.

We note that WSPDI $\CK_{\Ga,\Gb}'$ is slightly different from
$\CK_{\Ga,\Gb}^{\bb{M}}$ due to inequality (\ref{Pbar}). We note that
a related partial differential inclusion
\[
\CK''_{\Ga,\Gb}=\{\BGve(\Bx): \text{(\ref{Pbar}) holds},\
\BGve=e(\Bu),\ \Div T\BGve=0\}
\]
is weakly stable because quadratic forms
$q_{a}(\BGve)=(\Trc\BGve)^{2}-a|\BGve|^{2}$ are weakly lower
semicontinuous for any $a\le 1$, since they are nonnegative on the
corresponding wave cone $\GL=\{\Gl\tns{\BGx}:\Gl\in\bb{R},\
\BGx\in\bb{R}^{d}\}$. Nonetheless, we cannot use weak stability of
$\CK_{\Ga,\Gb}'$ and $\CK''_{\Ga,\Gb}$ to establish weak stability of
$\CK_{\Ga,\Gb}^{\bb{M}}$ directly. Hence, we still need
the appeal to Theorem~\ref{th:ER2WSPDI}.


Recall that our goal is the derivation of inequalities that delineate
the part of the algebraic variety (\ref{RPN}), (\ref{Betti}) that is weakly stable.
Now that we have a characterization of (\ref{cr1}) in terms of
$\BGve$, $\BGs$, we can proceed to characterize (\ref{cr}) in
terms of
\[
\bb{F}=\mat{\BGve_{1}}{\BGve_{2}}{\BGs_{1}}{\BGs_{2}}.
\]
We first define the set
\[
  K_{\Ga,\Gb}^{\circ}=\left\{\mat{\BGve_{1}}{\BGve_{2}}{\BGs_{1}}{\BGs_{2}}:
    (\BGve_{1},\BGs_{1})\in P_{\Ga,\Gb},\ \mbox{ and (\ref{RPN}) holds}\right\},
\]
where $P_{\Ga,\Gb}$ is defined by (\ref{Pdef}).
We note that the set $K_{\Ga,\Gb}^{\circ}$ is not a closed subset of
$\Sym(\bb{R}^{d})$. We have the following characterization of its
closure.

\begin{theorem}
  \label{th:Kabar}
  $\bb{F}\in\bra{K^{\circ}_{\Ga,\Gb}}$ \IFF $(\BGve_{i},\BGs_{i})\in\bra{P_{\Ga,\Gb}}$, $i=1,2$; the
  block-components of $\bb{F}$ satisfy (\ref{RPN}) and (\ref{Betti})
  or, if
  \begin{equation}
    \label{F00}
    \bb{F}=\mat{\BGve_{1}}{\BGve_{2}}{\mu_{0}T\BGve_{1}}{\mu_{0}T\BGve_{2}}, 
  \end{equation}
then $\bb{F}\in\bra{K_{\Ga,\Gb}^{\circ}}$ \IFF $\BGve_{1}$ satisfies (\ref{Pbar}) and
 \begin{equation}
  \label{e1e2}
  |\BGve_{1}\Trc\BGve_{2}-\BGve_{2}\Trc\BGve_{1}|^{2}\le
  \Gk(|\BGve_{1}|^{2}|\BGve_{2}|^{2}-\av{\BGve_{1},\BGve_{2}}^{2}),
\end{equation}
where
\[
\Gk=\frac{(\Gb-\mu_{0})(\mu_{0}-\Ga)}{\mu_{0}(\Ga+\Gb+(d-2)\mu_{0})}.
\]
Moreover, (\ref{cr}) holds \IFF $\bb{F}\in\bra{K^{\circ}_{\Ga,\Gb}}$.
\end{theorem}
Combining Theorem~\ref{th:Kabar} with Theorem~\ref{th:ER2WSPDI} we
obtain
\begin{theorem}
  \label{th:RPNPDI}
  Define
\begin{equation}
  \label{RPNPDI}
  \CK_{\Ga,\Gb}=\left\{\bb{F}=\mat{\BGve_{1}}{\BGve_{2}}{\BGs_{1}}{\BGs_{2}}:\BGve_{i}=e(\Bu_{i}),\
\Div\BGs_{i}=0, i=1,2,\ \bb{F}\in\bra{K_{\Ga,\Gb}^{\circ}}\right\}.
\end{equation}
Then $\CK_{\Ga,\Gb}$ is a WSPDI.  
\end{theorem}
Once again, since equations (\ref{RPN}), (\ref{Betti}) themselves has been shown to
be weakly unstable, the only way to see that (\ref{RPNPDI}) is a WSPDI
is via Theorem~\ref{th:ER2WSPDI}, even though some of the inequalities
defining (\ref{RPNPDI}) can be seen to be weakly stable directly.

We now show how the obtained explicit descriptions of
$\bra{P_{\Ga,\Gb}}$ and $\bra{K^{\circ}_{\Ga,\Gb}}$ leads to
Theorem~\ref{th:RPNmain}. To prove it, 
we consider the union of compact subsets $\bra{K^{\circ}_{\Ga,\Gb}}$ as
$\Ga\downarrow 0$ and $\Gb\uparrow\infty$. We will obtain the set
$K_{\infty}$ of block-matrices $\bb{F}$, whose block-components
satisfy equations (\ref{RPN}) and (\ref{Betti}), in addition to inequalities
\begin{equation}
  \label{ineqinf}
  \mu_{0}\av{\BGs_{i},\BGve_{i}}>\av{T^{-1}\BGs_{i},\BGs_{i}},\quad
  \av{\BGs_{i},\BGve_{i}}>\mu_{0}\av{T\BGve_{i},\BGve_{i}},\quad i=1,2
\end{equation}
$K_{\infty}$ will also contain matrices of the form
\[
  \bb{F}_{1}=\mat{\BGve_{1}}{\BGve_{2}}{\mu_{0}T\BGve_{1}}{\BGs_{2}},\quad
  \bb{F}_{2}=\mat{\BGve_{1}}{\BGve_{2}}{\BGs_{1}}{\mu_{0}T\BGve_{2}},
\]
where blocks $\BGve_{i}$ of $\bb{F}_{i}$ are either 0 or must satisfy
\begin{equation}
  \label{Pinf}
  |\Trc\BGve_{i}|<|\BGve_{i}|,
\end{equation}
provided components $\BGve_{\bar{i}}$, $\BGs_{\bar{i}}$ satisfy
(\ref{ineqinf}), where $\bar{i}=3-i$, $i=1,2$.
In addition, $K_{\infty}$ will contain matrices of
the form (\ref{F00}), whose block-components must satisfy
$|\Trc\BGve_{i}|<|\BGve_{i}|$, $i=1,2$, and
\[
|\BGve_{1}\Trc\BGve_{2}-\BGve_{2}\Trc\BGve_{1}|^{2}<
  |\BGve_{1}|^{2}|\BGve_{2}|^{2}-\av{\BGve_{1},\BGve_{2}}^{2}
\]
Finally, $\bb{F}=0$ is also in $K_{\infty}$. The set $K_{\infty}$ has
the property that every compact subset of $K_{\infty}$ must be
contained in $\bra{K^{\circ}_{\Ga,\Gb}}$ for some $\Ga<\mu_{0}<\Gb$.
In this case, (\ref{RPNinf})
can be regarded as WSPDI in the sense that every weakly convergent in
$L^{2}$ sequence $\bb{F}_{n}(\Bx)$ that is contained in a compact
subset of $K_{\infty}$ will have a weak limit $\bb{F}(\Bx)\in
K_{\infty}$. Indeed, any compact subset of $K_{\infty}$ will be
contained in some set $\bra{K_{\Ga,\Gb}^{\circ}}$ for sufficiently
small $\Ga>0$ and sufficiently large $\Gb>0$. Thus, $\bb{F}(\Bx)\in
\bra{K_{\Ga,\Gb}^{\circ}} \subset K_{\infty}$, since $\CK_{\Ga,\Gb}$,
given by (\ref{RPNPDI}) is a WSPDI.

\section{Conclusions}
In summary, we have found the weakly stable partial differential
inclusions associated with a large number of  exact relations in the
theory of composites. In all these examples, if an WSPDI is not
associated with a null Lagrangian then one can find examples of
sequences violating  the boundedness and coercivity conditions,
showing that the equalities of the WSPDI are not weakly stable. In most
examples the WSPDIs come from level sets of null-Lagrangians. WSPDIs
that lie on the variety described by vanishing of Schur complements
are shown to be consequences of the boundedness and coercivity
conditions (\ref{Mabu}) of sufficiently many copies of the $\CE$- and
$\CJ$-fields. The one example described
in Section~\ref{sec:4}, that does not fit into the above
universal frameworks, comes from elasticity, where the elasticity tensor is a rank-one
tensor field plus a null-Lagrangian. It appears to be genuinely different
--- the equalities of the associated WSPDIs are cubic equations in the
stress and strain fields and we see no way of deriving them without
the reduction to the theory of exact relations in composites. 

We have not considered many other exact relations described in
\cite{grabk2}, nor those in more general physical contexts like
three-dimensional piezoelectricity in materials with columnar
microstructure. All of the above ERs are rotationally-invariant. The
set of general, not necessarily rotationally-invariant ERs is vastly
larger and we have not considered those, apart from the uniform field relations in section \ref{sec:3.3}, or the affiliated exact relations in section \ref{sec:3.5}. 
These could be rich sources of additional WSPDIs. However,
while such exact relations can be obtained by solving a set of
algebraic equations,
at present there are no effective tools for accomplishing such tasks and
generating
lists (preferably exhaustive) of such ERs in sufficiently high-dimensional physical contexts. For this reason
these classes of ERs have not been explored.

\section*{Acknowledgements}
The authors are grateful to Sergio Conti who kindly pointed out the
counterexample in Section \ref{sec:3.2}. YG was supported by the
 National Science Foundation under Grant No. DMS-2305832. GWM was supported by the
 National Science Foundation under Grant No. DMS-2107926.

\appendix

 \section{WSPDI corresponding to ER (\ref{RPNER})}
\label{app:RPN}

\subsection{Proof of Theorem~\ref{th:MDab}}
Let us determine when $\SFC$, given by (\ref{RPNER}) belongs to $\CM(\Ga,\Gb)$. We note that since $\SFC$
is symmetric, the condition $\SFC^{-1}\ge\Gb^{-1}$ is equivalent to $\SFC\le\Gb$.
The inequality
$\Ga\le\SFC\le\Gb$ is equivalent to
\[
  \av{\Bc,\BGve}^{2}+\mu_{0}(|\BGve|^{2}-(\Trc\BGve)^{2})\ge\Ga|\BGve|^{2},\quad
  \av{\Bc,\BGve}^{2}+\mu_{0}(|\BGve|^{2}-(\Trc\BGve)^{2})\le\Gb|\BGve|^{2}.
\]
We first observe that we can easily find a non-zero $\BGve$, such that
$\av{\Bc,\BGve}=\Trc\BGve=0$. It follows that we must have
$\Ga\le\mu_{0}\le\Gb$. Our next observation is that if $\BR\in O(d)$, then
\[
\av{T(\BR\BGve\BR^{T}),\BR\BGve\BR^{T}}=\av{T\BGve,\BGve}.
\]
We then recall $\av{\Bc,\BR\BGve\BR^{T}}$ as a function of $\BR\in
O(d)$ is minimized by the rotation that makes $\BR\BGve\BR^{T}$
diagonal in the orthonormal basis in which $\Bc$ is diagonal.
Thus, \WLOG, we can replace $\Bc$ with the diagonal matrix of its
eigenvalues and examine only diagonal matrices $\BGve$.
If $\Be\in\bb{R}^{d}$ is the vector of the diagonal elements of $\BGve$
and $\BGl$ is the vector of eigenvalues of $\Bc$, then we must have
\[
\Ga|\Be|^{2}\le(\BGl\cdot\Be)^{2}+\mu_{0}(|\Be|^{2}-(\Be\cdot\Bone)^{2})\le\Gb|\Be|^{2},
\]
where all $d$ components of the vector $\Bone$ are equal to 1.
In other words we must have
\[
  (\mu_{0}-\Ga)\BI_{d}+\tns{\BGl}\ge\mu_{0}\tns{\Bone},\quad
  (\Gb-\mu_{0})\BI_{d}+\mu_{0}\tns{\Bone}\ge \tns{\BGl}.
\]
This is equivalent to
\[
  \mu_{0}((\mu_{0}-\Ga)\BI+\tns{\BGl})^{-1}\Bone\cdot\Bone\le1,\quad
  ((\Gb-\mu_{0})\BI_{d}+\mu_{0}\tns{\Bone})^{-1}\BGl\cdot\BGl\le1.
\]
Computing the matrix inverses
\[
\mu_{0}((\mu_{0}-\Ga)\BI+\tns{\BGl})^{-1}=\frac{\mu_{0}}{\mu_{0}-\Ga}\left(\BI-\frac{\tns{\BGl}}{\mu_{0}-\Ga+|\BGl|^{2}}\right),
\]
\[
  ((\Gb-\mu_{0})\BI_{d}+\mu_{0}\tns{\Bone})^{-1}=\nth{\Gb-\mu_{0}}
  \left(\BI_{d}-\frac{\mu_{0}\tns{\Bone}}{\Gb-\mu_{0}+\mu_{0}d}\right),
\]
we obtain
\[
  d-\frac{(\Trc\Bc)^{2}}{\mu_{0}-\Ga+|\Bc|^{2}}<1-\frac{\Ga}{\mu_{0}},\quad
  |\Bc|^{2}-\frac{\mu_{0}(\Trc\Bc)^{2}}{\Gb-\mu_{0}+\mu_{0}d}\le\Gb-\mu_{0},
\]
or equivalently
\begin{equation}
  \label{RPNMab}
    0\le\mu_{0}-\Ga\le\frac{(\Trc\Bc)^{2}}{d-1+\frac{\Ga}{\mu_{0}}}-|\Bc|^{2},\quad
  |\Bc|^{2}-\frac{(\Trc\Bc)^{2}}{d-1+\frac{\Gb}{\mu_{0}}}\le\Gb-\mu_{0}. 
\end{equation}
We also must add the inequality
\begin{equation}
  \label{CS}
  |\Bc|^{2}\ge\frac{(\Trc\Bc)^{2}}{d}, 
\end{equation}
satisfied by any matrix $\Bc$. In the
$((\Trc\Bc)^{2},|\Bc|^{2})$-plane, the inequalities (\ref{RPNMab}),
(\ref{CS}) correspond to a triangle in the first quadrant, provided
(\ref{muineq}) holds. The vertices of this triangle have coordinates
\begin{equation}
  \label{vert}
    \left(\frac{\Gth_{\Ga}\Gth_{\Gb}}{\mu_{0}},\Gth_{\Ga}+\Gth_{\Gb}-d\mu_{0}\right),\
  (d\Gth_{\Ga},\Gth_{\Ga}),\ (d\Gth_{\Gb},\Gth_{\Gb}), 
\end{equation}
where $\Gth_{\Ga}$, $\Gth_{\Gb}$ are defined in (\ref{thetab}).
If $\mu_{0}=\Ga$, inequalities (\ref{RPNMab}) and (\ref{CS}) place
$((\Trc\Bc)^{2},|\Bc|^{2})$ onto the line segment
$(\Trc\Bc)^{2}=d|\Bc|^{2}$, $0\le|\Bc|^{2}\le\Gth_{\Gb}$ into which
the triangle (\ref{vert}) degenerates when $\mu_{0}=\Ga$.
If $\mu_{0}=\Gb$, inequalities (\ref{RPNMab}) and (\ref{CS}) place
$((\Trc\Bc)^{2},|\Bc|^{2})$ onto an infinite ray
$(\Trc\Bc)^{2}=d|\Bc|^{2}$, $|\Bc|^{2}\ge\Gth_{\Ga}$, which is
\emph{not} what the triangle (\ref{vert}) degenerates into\footnote{This strange
  discontinuity happens because the derivation of the coordinates of
  the triangle vertices (\ref{vert}) would involve a division by zero,
  when $\mu_{0}=\Gb$, but not when $\mu_{0}=\Ga$. A simple example of
  this effect is the behavior of the set $\{(x,y):x\ge 0,\ y\ge 0,\
  x+\Ge y\le\Ge\}$, which converges to the interval $[0,1]$ of the $y$
  axis as $\Ge\to 0^{+}$. However, setting $\Ge=0$ in the inequalities
we obtain the entire nonnegative $y$-semiaxis.} when $\mu_{0}=\Gb$.
We therefore eliminate these degenerate cases by assuming that
inequalities (\ref{muineq}) hold. For future reference we define
\begin{equation}
  \label{tri}
  \GD_{\Ga,\Gb}=\{\Bc\in\Sym(\bb{R}^{d}):\Trc\Bc\ge 0\text{ and
    inequalities (\ref{RPNMab}) hold}\}.
\end{equation}
We note that if $\Bc\in\GD_{\Ga,\Gb}$, then $\Bc$ must be a positive definite
matrix. Indeed, if $\Trc\Bc\ge 0$ and $\Bc$ has at most
$d-1$ positive eigenvalues, labeled so that $\Gl_{d}\le 0$, then
\[
  0\le\Trc\Bc\le\sum_{j=1}^{d-1}\Gl_{j}\le\sqrt{(d-1)\sum_{j=1}^{d-1}\Gl^{2}_{j}}\le
\sqrt{d-1}|\Bc|.  
\]
However, all vertices (\ref{vert}) satisfy
\begin{equation}
  \label{pd}
  |\Bc|^{2}<\frac{(\Trc\Bc)^{2}}{d-1}, 
\end{equation}
 since two of the vertices
satisfy
\[
|\Bc|^{2}=\frac{(\Trc\Bc)^{2}}{d}<\frac{(\Trc\Bc)^{2}}{d-1},
\]
while the third satisfies
\[
|\Bc|^{2}-\frac{(\Trc\Bc)^{2}}{d-1}=\Gth_{\Ga}+\Gth_{\Gb}-d\mu_{0}-\frac{\Gth_{\Ga}\Gth_{\Gb}}{\mu_{0}(d-1)}=-\frac{(d-1)\mu_{0}^{2}+\Ga\Gb}{\mu_{0}(d-1)}<0.
\]
\begin{lemma}
  \label{lem:cx}
the set $\GD_{\Ga,\Gb}$ has a non-empty
interior in $\Sym(\bb{R}^{d})$ and is convex.  
\end{lemma}
\begin{proof}
  Since the triangle with vertices (\ref{vert}) has non-empty
  interior, it is clear that so does $\GD_{\Ga,\Gb}$.  The convexity
  of $\GD_{\Ga,\Gb}$, however, is not
obvious, since the functions
\[
q_{a}(\Bc)=|\Bc|^{2}-a(\Trc\Bc)^{2}
\]
are not convex, when $a>1/d$. Nonetheless, we will show that all of its negative sublevel sets are
convex. Indeed, if $\Bc_{1}$ and $\Bc_{2}$ are such that
$q_{a}(\Bc_{i})\le b<0$, $i=1,2$, then
\begin{multline*}
    q_{a}(\Gl\Bc_{1}+(1-\Gl)\Bc_{2})=\Gl^{2}q_{a}(\Bc_{1})+(1-\Gl)^{2}q_{a}(\Bc_{2})+\\
  2\Gl(1-\Gl)(\av{\Bc_{1},\Bc_{2}}-a\Trc(\Bc_{1})\Trc(\Bc_{2}))\le b(\Gl^{2}+(1-\Gl)^{2})+\\
  2\Gl(1-\Gl)(|\Bc_{1}||\Bc_{2}|-\sqrt{(|\Bc_{1}|^{2}-b)(|\Bc_{2}|^{2}-b)})\le\\
 b(\Gl^{2}+(1-\Gl)^{2})+2b\Gl(1-\Gl)=b,
\end{multline*}
since
\[
|\Bc_{1}||\Bc_{2}|-\sqrt{(|\Bc_{1}|^{2}-b)(|\Bc_{2}|^{2}-b)}\le b.
\]
Indeed,
\[
(|\Bc_{1}|^{2}-b)(|\Bc_{2}|^{2}-b)-(|\Bc_{1}||\Bc_{2}|-b)^{2}=(-b)(|\Bc_{1}|-|\Bc_{2}|)^{2}\ge 0.
\]
We also note that functions $q_{a}$ are convex whenever $a\le
1/d$. It remains to observe that inequalities (\ref{RPNMab}) in the
definition of $\GD_{\Ga,\Gb}$ can be written as
\[
  q_{\frac{\mu_{0}}{\Gth_{\Ga}}}(\Bc)\le\Ga-\mu_{0},\quad
  q_{\frac{\mu_{0}}{\Gth_{\Gb}}}(\Bc)\le\Gb-\mu_{0},
\]
while
\[
\frac{\mu_{0}}{\Gth_{\Ga}}>\nth{d},\quad \frac{\mu_{0}}{\Gth_{\Gb}}<\nth{d}.
\]
\end{proof}

\subsection{Proof of Theorem~\ref{th:Pab}}
Using formula (\ref{csol}), we compute\footnote{The calculations below
have been verified with the computer algebra system Maple.}
\[
(\Trc\Bc)^{2}=\frac{(\Trc\BGs_{1}+(d-1)\mu_{0}\Trc\BGve_{1})^{2}}{\av{\BGs_{1},\BGve_{1}}-\mu_{0}\av{T\BGve_{1},\BGve_{1}}},
\]
\[
  |\Bc|^{2}=\frac{|\BGs_{1}|^{2}-2\mu_{0}\av{\BGs_{1},\BGve_{1}}+2\mu_{0}\Trc\BGve_{1}\Trc\BGs_{1}
    +\mu_{0}^{2}(|\BGve_{1}|^{2}+(d-2)(\Trc\BGve_{1})^{2})}
  {\av{\BGs_{1},\BGve_{1}}-\mu_{0}\av{T\BGve_{1},\BGve_{1}}}.
\]
Hence,
\[
d|\Bc|^{2}-(\Trc\Bc)^{2}=\frac{d|\BGs_{1}-\mu_{0}\BGve_{1}|^{2}-(\Trc(\BGs_{1}-\mu_{0}\BGve_{1}))^{2}}
{\av{\BGs_{1},\BGve_{1}}-\mu_{0}\av{T\BGve_{1},\BGve_{1}}}.
\]
This shows that inequality (\ref{CS}) holds whenever inequality
(\ref{ineq}) is satisfied. We also compute
\[
(\Trc\Bc)^{2}-(d-1)|\Bc|^{2}-\mu_{0}(d-1)=\frac{(\Trc\BGs_{1})^{2}-(d-1)|\BGs_{1}|^{2}
    +\mu_{0}(d-1)\av{\BGs_{1},\BGve_{1}}}{\av{\BGs_{1},\BGve_{1}}-\mu_{0}\av{T\BGve_{1},\BGve_{1}}}.
\]
We observe that
\begin{equation}
  \label{Tinv}
  T^{-1}\BGs=\BGve=\BGs-\frac{(\Trc\BGs)\BI_{d}}{d-1},
\end{equation}
so that
\[
 \frac{(\Trc\Bc)^{2}}{d-1}-|\Bc|^{2}-\mu_{0}=
  \frac{\mu_{0}\av{\BGs_{1},\BGve_{1}}-\av{T^{-1}\BGs_{1},\BGs_{1}}}
  {\av{\BGs_{1},\BGve_{1}}-\mu_{0}\av{T\BGve_{1},\BGve_{1}}}.
\]
The inequalities (\ref{RPNMab}) then become
\begin{equation}
  \label{preRPNa}
    \frac{\mu_{0}\av{\BGs_{1},\BGve_{1}}-\av{T^{-1}\BGs_{1},\BGs_{1}}}
{\av{\BGs_{1},\BGve_{1}}-\mu_{0}\av{T\BGve_{1},\BGve_{1}}}\ge
\rho(\Ga)\frac{(\Trc\BGs_{1}+(d-1)\mu_{0}\Trc\BGve_{1})^{2}}{\av{\BGs_{1},\BGve_{1}}-\mu_{0}\av{T\BGve_{1},\BGve_{1}}}-\Ga, 
\end{equation}
\begin{equation}
  \label{preRPNb}
    \frac{\mu_{0}\av{\BGs_{1},\BGve_{1}}-\av{T^{-1}\BGs_{1},\BGs_{1}}}
{\av{\BGs_{1},\BGve_{1}}-\mu_{0}\av{T\BGve_{1},\BGve_{1}}}\ge
\rho(\Gb)\frac{(\Trc\BGs_{1}+(d-1)\mu_{0}\Trc\BGve_{1})^{2}}{\av{\BGs_{1},\BGve_{1}}-\mu_{0}\av{T\BGve_{1},\BGve_{1}}}-\Gb.
\end{equation}

It is clear that the set $P_{\Ga,\Gb}\subset\Sym(\bb{R}^{d})\times\Sym(\bb{R}^{d})$ is
not closed. Curiously, rewriting inequalities (\ref{preRPNa}) and (\ref{preRPNb}) as
\begin{multline}
  \label{RPNalpha}
 (\mu_{0}+\Ga)\av{\BGs_{1},\BGve_{1}}-\av{T^{-1}\BGs_{1},\BGs_{1}}\ge\\
 \rho(\Ga)(\Trc\BGs_{1}+(d-1)\mu_{0}\Trc\BGve_{1})^{2}+
 \Ga \mu_{0}\av{T\BGve_{1},\BGve_{1}}, 
\end{multline}
\begin{multline}
  \label{RPNbeta}
 (\mu_{0}+\Gb)\av{\BGs_{1},\BGve_{1}}-\av{T^{-1}\BGs_{1},\BGs_{1}}\ge\\
 \rho(\Gb)(\Trc\BGs_{1}+(d-1)\mu_{0}\Trc\BGve_{1})^{2}+
 \Gb\mu_{0}\av{T\BGve_{1},\BGve_{1}}, 
\end{multline}
and augmenting them by the inequality (\ref{eqineq}) describes a set
\emph{strictly larger} than $\bra{P_{\Ga,\Gb}}$.\footnote{This is very similar to how the
inequalities $x>0$ and $xy\ge 0$ describe the first quadrant with the
$y$-axis removed. However, changing the stric inequality $x>0$ to
$x\ge 0$ now described the closure of the first quadrant with the
addition of the negative $y$-axis.} Indeed, for an arbitrary matrix
$\BGve_{1}$, setting $\BGs_{1}=\mu_{0}T\BGve_{1}$ we obtain a pair $\BGve_{1}$, $\BGs_{1}$ satisfying (\ref{RPNalpha}),  (\ref{RPNbeta}),
  and (\ref{eqineq}). The lemma below shows that not every such pair is a limit of
  points from the set $P_{\Ga,\Gb}$.
\begin{lemma}
  \label{lem:ce0}
  Suppose that $(\BGve_{1},\BGs_{1})\in\bra{P_{\Ga,\Gb}}\setminus
  P_{\Ga,\Gb}$. Then there exists $\Bc\in\GD_{\Ga,\Gb}$, such that
  $\av{\Bc,\BGve_{1}}=0$. Moreover,
\begin{equation}
  \label{nceps}
  (\Trc\BGve_{1})^{2}\le\left(1-\frac{\Ga}{\mu_{0}}\right)|\BGve_{1}|^{2}. 
\end{equation}
It is now obvious that not every symmetric matrix $\BGve_{1}$ satisfies
inequality (\ref{nceps}) (e.g. multiples of the identity do not).
\end{lemma}
\begin{proof}
Suppose
  \[
\lim_{n\to\infty}\BGve_{n}=\BGve_{1},\quad \lim_{n\to\infty}\BGs_{n}=\BGs_{1}=\mu_{0}T\BGve_{1},
\]
while
\begin{equation}
  \label{csoln}
  \Bc_{n}=\frac{\BGs_{n}-\mu_{0}T\BGve_{n}}{\sqrt{\av{\BGs_{n},\BGve_{n}}-\mu_{0}\av{T\BGve_{n},\BGve_{n}}}}\in\GD_{\Ga,\Gb}.
\end{equation}
Since $\GD_{\Ga,\Gb}$, given by (\ref{tri}),
is a compact set, we can assume, \WLOG, that $\Bc_{n}\to\Bc\in\GD_{\Ga,\Gb}$.
But then, taking inner product of $\Bc_{n}$ and $\BGve_{n}$ in
(\ref{csoln}) we obtain
\[
\av{\Bc_{n},\BGve_{n}}=\sqrt{\av{\BGs_{n},\BGve_{n}}-\mu_{0}\av{T\BGve_{n},\BGve_{n}}}.
\]
Passing to the limit as $n\to\infty$ we obtain
$\av{\Bc,\BGve_{1}}=0$. Moreover, since $\SFC\in\CM(\Ga,\Gb)$, $\BGve_{1}$ must satisfy
\[
\Ga|\BGve_{1}|^{2}\le\av{\SFC\BGve_{1},\BGve_{1}}=\mu_{0}\av{T\BGve_{1},\BGve_{1}}=\mu_{0}(|\BGve_{1}|^{2}-(\Trc\BGve_{1})^{2}),
\]
which is equivalent to (\ref{nceps}).
\end{proof}

\subsection{Proof of Theorem~\ref{th:Pabar}.}
We now consider the natural question of the explicit description of the closure
$\bra{P_{\Ga,\Gb}}$. Clearly, the points in $\bra{P_{\Ga,\Gb}}\setminus P_{\Ga,\Gb}$ must satisfy
equality in (\ref{eqineq}).
\begin{lemma}
  \label{lem:degen}
If $\BGs_{1}$ and $\BGve_{1}$ are such that
(\ref{eqineq}) holds as equality, while inequalities (\ref{RPNalpha})
and (\ref{RPNbeta}) are satisfied then we must have
$\BGs_{1}=\mu_{0}T\BGve_{1}$, which means that inequalities (\ref{RPNalpha})
and (\ref{RPNbeta}) are satisfied as equalities.
\end{lemma}
\begin{proof}
Let
\[
\BM=\BGs_{1}-\mu_{0}T\BGve_{1}.
\]
Then equality in (\ref{eqineq}) can be written as
\begin{equation}
  \label{eqeq}
  \av{\BM,\BGve_{1}}=0.
\end{equation}
In that case inequality (\ref{RPNalpha}) is a consequence of
inequality (\ref{RPNbeta}), which now reads
\[
  -\av{\BM,T^{-1}\BGs_{1}}\ge\rho(\Gb)(\Trc\BM)^{2}.
\]
We note that inequalities (\ref{muineq}) imply
\[
\rho(\Gb)>\nth{d(d-1)}.
\]
Thus,
\begin{equation}
  \label{beta}
-\av{\BM,T^{-1}\BGs_{1}}\ge\frac{(\Trc\BM)^{2}}{d(d-1)},
\end{equation}
where the inequality is strict, unless $\Trc\BM=0$.
Multiplying (\ref{eqeq}) by $\mu_{0}$ and adding to (\ref{beta}) we-obtain
\begin{equation}
  \label{border}
  -\av{T^{-1}\BM,\BM}\ge\frac{(\Trc\BM)^{2}}{d(d-1)}
\end{equation}
Using formula (\ref{Tinv}) we see that
\[
-\av{T^{-1}\BM,\BM}=\frac{(\Trc\BM)^{2}}{d-1}-|\BM|^{2}.
\]
Hence, inequality (\ref{border}) reads
\[
|\BM|^{2}\le\nth{d}(\Trc\BM)^{2}.
\]
Since, every matrix satisfies
\[
|\BM|^{2}\ge\nth{d}(\Trc\BM)^{2},
\]
inequality (\ref{beta}) cannot be strict. But that means that
$\Trc(\BM)=0$ and
\[
|\BM|^{2}=\nth{d}(\Trc\BM)^{2}=0.
\]
\end{proof}
We have already shown that not all points $(\BGve_{1},\BGs_{1})$ of the subspace
$\BGs_{1}=\mu_{0}T\BGve_{1}$ lie in $\bra{P_{\Ga,\Gb}}$. 
\begin{theorem}
  \label{th:RPNMab}
  Suppose inequalities (\ref{muineq}) are satisfied, and
  suppose that $\BGve_{1}\in\Sym(\bb{R}^{d})$ is such that
  $\av{\Bc,\BGve_{1}}=0$ for some $\Bc\in\GD_{\Ga,\Gb}$. Then the pair $\BGve_{1}$, $\BGs_{1}=\mu_{0}T\BGve_{1}$ is a limit point of $P_{\Ga,\Gb}$.
\end{theorem}
\begin{proof}
  Let $\BGve_{1}$ and $\Bc$ be as in the assumptions of the theorem, and let
  $\Gd_{n}>0$ be such that $\Gd_{n}\to 0$.
  Let 
  \[
\BGve_{n}=\BGve_{1}+\Gd_{n}\frac{\Bc}{|\Bc|^{2}},\quad \BGs_{n}=\mu_{0}T\BGve_{n}+\Gd_{n}\Bc.
\]
Then
\[
\av{\BGs_{n}-\mu_{0}T\BGve_{n},\BGve_{n}}=\Gd_{n}\av{\Bc,\BGve_{n}}=\Gd_{n}^{2}>0.
\]
Finally, observe that if we substitute $\BGve_{n}$ and $\BGs_{n}$ into
inequalities (\ref{preRPNa}) and (\ref{preRPNb}), we will obtain
inequalities (\ref{RPNMab}) for $\Bc$. To see this, we denote
\[
\BM_{n}=\BGs_{n}-\mu_{0}T\BGve_{n},
\]
and observe that inequalities (\ref{preRPNa}) and (\ref{preRPNb}) can
be written as
\begin{equation}
  \label{Ma}
  -\frac{\av{\BM_{n},T^{-1}\BGs_{n}}}{\av{\BM_{n},\BGve_{n}}}\ge\rho(\Ga)\frac{(\Trc\BM_{n})^{2}}{\av{\BM_{n},\BGve_{n}}}-\Ga, 
\end{equation}
and
\begin{equation}
  \label{Mb}
  -\frac{\av{\BM_{n},T^{-1}\BGs_{n}}}{\av{\BM_{n},\BGve_{n}}}\ge\rho(\Gb)\frac{(\Trc\BM_{n})^{2}}{\av{\BM_{n},\BGve_{n}}}-\Gb, 
\end{equation}
For our specific choices of $\BGve_{n}$ and $\BGs_{n}$ we have
\[
\av{\BM_{n},\BGve_{n}}=\Gd_{n}^{2},\quad (\Trc\BM_{n})^{2}=\Gd_{n}^{2}(\Trc\Bc)^{2}
\]
and therefore
\[
  \av{\av{\BM_{n},T^{-1}\BGs_{n}}}=\av{\Gd_{n}\Bc,\mu_{0}\BGve_{n}+\Gd_{n}T^{-1}\Bc}=
  \Gd_{n}^{2}(\mu_{0}+\av{\Bc,T^{-1}\Bc}).
\]
Hence, inequalities (\ref{Ma}) and (\ref{Mb}) become
\[
  -(\mu_{0}+\av{\Bc,T^{-1}\Bc})\ge\rho(\Ga)(\Trc\Bc)^{2}-\Ga,
\]
\[
-(\mu_{0}+\av{\Bc,T^{-1}\Bc})\ge\rho(\Gb)(\Trc\Bc)^{2}-\Gb,
\]
which are equivalent to inequalities (\ref{RPNMab}) for $\Bc$. Thus,
we have shown that $(\BGve_{n},\BGs_{n})\in P_{\Ga,\Gb}$ and hence, $(\BGve_{1},\BGs_{1})\in\bra{P_{\Ga,\Gb}}$.
\end{proof}
\begin{corollary}
  \label{cor:c2P}
  \[
\BGs=(\tns{\Bc}+\mu_{0}T)\BGve
\]
for some $\Bc\in\GD_{\Ga,\Gb}$ \IFF $(\BGve,\BGs)\in\bra{P_{\Ga,\Gb}}$.
\end{corollary}
\begin{proof}
 If $\BGs=(\tns{\Bc}+\mu_{0}T)\BGve$ for some $\Bc\in\GD_{\Ga,\Gb}$, and $\av{\Bc,\BGve}\not=0$, then
(\ref{ineq}) holds and therefore inequalities (\ref{RPNalpha}) and
(\ref{RPNbeta}) hold. Hence $(\BGve,\BGs)\in P_{\Ga,\Gb}$. If
$\av{\Bc,\BGve}=0$, then Theorem~\ref{th:RPNMab} implies that
$(\BGve,\BGs)\in\bra{P_{\Ga,\Gb}}$.

Conversely, if
$(\BGve,\BGs)\in P_{\Ga,\Gb}$ then formula (\ref{csol}) gives
$\Bc\in\GD_{\Ga,\Gb}$, such that $\BGs=(\tns{\Bc}+\mu_{0}T)\BGve$. If
$(\BGve,\BGs)\in\bra{P_{\Ga,\Gb}}\setminus P_{\Ga,\Gb}$, then
$\BGs=\mu_{0}T\BGve$, while
Lemma~\ref{lem:ce0} shows that there exists $\Bc\in\GD_{\Ga,\Gb}$,
such that $\av{\Bc,\BGve}=0$. But then $\BGs=(\tns{\Bc}+\mu_{0}T)\BGve$.
\end{proof}
We remark that if $\Bc$ and the pair $\BGve_{1}$, $\BGs_{1}$ as in
Theorem~\ref{th:RPNMab}, then in its proof we have constructed a sequence
$(\BGve_{n},\BGs_{n})\in P_{\Ga,\Gb}$, such that $(\BGve_{n},\BGs_{n})\to
(\BGve_{1},\BGs_{1})$, while
\[
\BGs_{n}=(\tns{\Bc}+\mu_{0}T)\BGve_{n}.
\]

Now we consider the question of characterizing those matrices
$\BGve\in\Sym(\bb{R}^{d})$ for which there exists $\Bc\in\GD_{\Ga,\Gb}$, such that $\av{\BGve,\Bc}=0$.
\begin{theorem}
  \label{th:Pbar}
  Let $\BGve$ be a symmetric $d\times d$ matrix. Then there exists
  $\Bc\in\GD_{\Ga,\Gb}$, such that $\av{\BGve,\Bc}=0$ \IFF inequality
  (\ref{Pbar}) holds.
\end{theorem}
\begin{proof}
  We first note that if
$\Bc$ satisfies (\ref{RPNMab}), then so does $\BR\Bc\BR^{T}$ for any
$\BR\in SO(d)$.
\begin{lemma}
  \label{lem:R}
  Let $\Bc$ and $\BGve$ be two symmetric $d\times d$ matrices. Let
  $\BGl\in\bb{R}^{d}$ and $\Be\in\bb{R}^{d}$ be the lists of eigenvalues of $\Bc$ and $\BGve$,
  respectively, including multiplicity, listed in increasing order. Let $\Tld{\Be}$ be the
  list $\Be$ written backwards, i.e., in decreasing order. Then
  \[
\{\av{\BGve,\BR\Bc\BR^{T}}:\BR\in SO(d)\}=[\BGl\cdot\Tld{\Be},\BGl\cdot\Be].
  \]
\end{lemma}
\begin{proof}
  First we may assume, \WLOG, that $\BGve$ is a diagonal matrix, with
  the diagonal $\Be$.
  Next, it is easy to see that if $\BR_{*}$ is a critical point of
  the function $\phi(\BR)=\av{\BGve,\BR\Bc\BR^{T}}$, then
  $\BGve\Bc_{*}$ is a symmetric matrix, where
  $\Bc_{*}=\BR_{*}\Bc\BR_{*}^{T}$. Now it is easy to see that if
  $\BGve$ has blocks $\Ge_{1}\BI_{r_{1}},\ldots,\Ge_{p}\BI_{r_{p}}$,
  where $\Ge_{k}$ are \emph{distinct} eigenvalues of $\BGve$, then
  $\Bc_{*}$ must be a block-diagonal matrix with blocks of sizes
  $r_{1},\ldots,r_{p}$ for $\BGve\Bc_{*}$ to be symmetric. Finally, we
  may choose rotations $\BR_{1}\in SO(r_{1}),\ldots,\BR_{p}\in
  SO(r_{p})$, such that the block diagonal rotation matrix $\BR_{0}$ with blocks
  $\BR_{k}$ diagonalizes $\Bc_{*}$, while
  $\av{\BGve,\Bc_{*}}=\av{\BGve,\BR_{0}\Bc_{*}\BR_{0}^{T}}$. 

Since $SO(d)$ is connected and $\phi(\BR)$ is continuous, its range is
an interval
\[
I=\left[\min_{\BR\in SO(d)}\phi(\BR),\max_{\BR\in SO(d)}\phi(\BR)\right].
\]
We have shown that the minimum and maximum are achieved when $\BGve$
and $\Bc_{*}$ are simultaneously diagonal. Suppose $\Be'$ is an
ordering of eigenvalues of $\BGve$, such that
\[
\Be'\cdot\BGl=\min_{\BR\in SO(d)}\phi(\BR).
\]
Suppose now that there are indices $i<j$, such that
$e'_{i}<e'_{j}$. If $\Gl_{i}=\Gl_{j}$, then $\Gl_{k}=\Gl_{i}$ for all
$i\le k\le j$, since the eigenvalues $\BGl$ are ordered. But then
$\BGl\cdot\Be'$ does not depend on the order of $e'_{k}$, $i\le k\le
j$, which we can therefore arrange in the decreasing order. However,
if $\Gl_{i}<\Gl_{j}$, then we define $\Be''$ to be the list $\Be'$
with $\Be_{i}$ and $\Be_{j}$ switched. In that case
\[
  \BGl\cdot\Be'-\BGl\cdot\Be''=\Gl_{i}e_{i}+\Gl_{j}\Be_{j}-\Gl_{i}\Be_{j}-\Gl_{j}\Be_{i}=
  (\Gl_{i}-\Gl_{j})(e'_{i}-e'_{j})>0.
\]
Therefore, if the list $\Be'$ is minimizing, it must be in decreasing
order. Analogously, if the list $\Be$ is maximizing, it must be in
increasing order.
\end{proof}
Next we note that each point in the $((\Trc\Bc)^{2},|\Bc|^{2})$-plane
corresponds to many different matrices $\Bc$. Suppose
$\Be$ and $\BGl$ are vectors of eigenvalues of $\BGve$ and $\Bc$,
respectively. Then, we want to find formulas for
\begin{equation}
  \label{minmax}
  m(\Be;t,s)=\min_{\myatop{\BGl\cdot\Bone=t}{|\BGl|=s}}\BGl\cdot\Be,\quad M(\Be;t,s)=\max_{\myatop{\BGl\cdot\Bone=t}{|\BGl|=s}}\BGl\cdot\Be, 
\end{equation}
where $\Bone=(1,\ldots,1)\in\bb{R}^{d}$ and the values $t>0$ and $s>0$ are given. (They must satisfy $t^{2}\le
ds^{2}$). We observe that
\[
m(\Be;t,s)=sm\left(\Be;\frac{t}{s},1\right),\quad M(\Be;t,s)=sM\left(\Be;\frac{t}{s},1\right).
\]
Thus, we may assume, \WLOG, that $s=1$ in (\ref{minmax}). We solve
these optimization problems by including the linear constraint with a Lagrange
multiplier: for any $\Gth\in\bb{R}$ we have
\[
  \min_{\myatop{\BGl\cdot\Bone=t}{|\BGl|=1}}\BGl\cdot\Be=
  \min_{\myatop{\BGl\cdot\Bone=t}{|\BGl|=1}}[\BGl\cdot\Be-\Gth(\BGl\cdot\Bone-t)]\ge
 \min_{|\BGl|=1}[\BGl\cdot(\Be-\Gth\Bone)+\Gth t]=\BGl_{*}(\Gth)\cdot(\Be-\Gth\Bone)+\Gth t,
\]
where
\[
\BGl_{*}(\Gth)=-\frac{\Be-\Gth\Bone}{|\Be-\Gth\Bone|}.
\]
We then choose the Lagrange multiplier $\Gth=\Gth_{*}$ to solve
$\BGl_{*}(\Gth_{*})\cdot\Bone=t$. But then
\[
  \min_{\myatop{\BGl\cdot\Bone=t}{|\BGl|=1}}\BGl\cdot\Be\ge
  \BGl_{*}(\Gth_{*})\cdot(\Be-\Gth_{*}\Bone)+\Gth_{*}t=\BGl_{*}(\Gth_{*})\cdot\Be\ge \min_{\myatop{\BGl\cdot\Bone=t}{|\BGl|=1}}\BGl\cdot\Be.
\]
Thus,
\[
m(\Be;t,1)=\Gth_{*}t-|\Be-\Gth_{*}\Bone|,
\]
where
\[
\Trc\BGve-d\Gth_{*}=-t|\Be-\Gth_{*}\Bone|.
\]
This equation can be written as a quadratic equation for $\Gth_{*}$
\begin{equation}
  \label{qth}
  d(d-t^{2})\Gth_{*}^{2}-2(d-t^{2})\Gth_{*}\Trc\BGve+(\Trc\BGve)^{2}-t^{2}|\BGve|^{2}=0,
\end{equation}
where $\Gth_{*}$ must satisfy
\[
\Gth_{*}>\frac{\Trc\BGve}{d}.
\]
Similarly, for the maximization problem we have
\[
M(\Be;t,1)=\Gth^{*}t+|\Be-\Gth^{*}\Bone|,
\]
where the Lagrange multiplier $\Gth^{*}$ solves (\ref{qth}) and satisfies
\[
\Gth^{*}<\frac{\Trc\BGve}{d}.
\]
We conclude that if $\Gth_{-}<\Gth_{+}$ are the two roots of the quadratic equation
(\ref{qth}), then
\[
m(\Be;t,1)=\Gth_{+}t-|\Be-\Gth_{+}\Bone|,\quad M(\Be;t,1)=\Gth_{-}t+|\Be-\Gth_{-}\Bone|.
\]
We note that if there exists $\Bc\in\GD_{\Ga,\Gb}$, such that
$\av{\BGve,\Bc}=0$, then
\[
\Ga|\BGve|^{2}\le\av{\SFC\BGve,\BGve}=\mu_{0}\av{T\BGve,\BGve}=\mu_{0}(|\BGve|^{2}-(\Trc\BGve)^{2}),
\]
which implies that $|\Trc\BGve|<|\BGve|$. This inequality also follows
from (\ref{Pbar}). Another observation is that $\Bc\in\GD_{\Ga,\Gb}$
implies inequality (\ref{pd}) implies that in our notation reads $t^{2}>d-1$. Thus,
\[
(\Trc\BGve)^{2}-t^{2}|\BGve|^{2}<0,
\]
and therefore, $\Gth_{-}<0<\Gth_{+}$. We note that there exists
$\Bc\in\GD_{\Ga,\Gb}$ satisfying $\Trc\Bc=t>0$, $|\Bc|=s$, such
that $\av{\Bc,\BGve}=0$ \IFF
\[
m(\Be;t,s)\le 0\le M(\Be;t,s).
\]
Hence, we need to derive conditions on the vector of eigenvalues $\Be$
of $\BGve$ that guarantee that
\begin{equation}
  \label{av0}
  \Gth_{-}t +|\Be-\Gth_{-}\Bone|\ge 0,\quad \Gth_{+}t-|\Be-\Gth_{+}\Bone|\le 0. 
\end{equation}
Since $\Gth_{-}<0<\Gth_{+}$, inequalities (\ref{av0}) are equivalent to
\[
(\Gth_{\pm}t)^{2}\le|\Be-\Gth_{\pm}\Bone|^{2},
\]
or to
\begin{equation}
  \label{qineq}
  (d-t^{2})\Gth_{\pm}^{2}-2\Gth_{\pm}\Trc\BGve+|\BGve|^{2}\ge 0. 
\end{equation}
From (\ref{qth}) we obtain
\[
  (d-t^{2})\Gth_{\pm}^{2}=\frac{2(d-t^{2})}{d}\Gth_{\pm}\Trc\BGve-
  \frac{(\Trc\BGve)^{2}-t^{2}|\BGve|^{2}}{d}.
\]
Thus, (\ref{qineq}) is equivalent to
\[
\Gth_{\pm}\Trc\BGve\le\frac{(d+t^{2})|\BGve|^{2}-(\Trc\BGve)^{2}}{2t^{2}}.
\]
Using the explicit formula for the roots $\Gth_{\pm}$ of (\ref{qth}),
we obtain the constraints on $\BGve$ that guarantee that there exists
$\Bc\in\GD_{\Ga,\Gb}$ satisfying $\Trc\Bc=t>0$, $|\Bc|=s$, such
that $\av{\Bc,\BGve}=0$
\begin{equation}
  \label{fineq}
    \frac{|\Trc\BGve|t}{d}\sqrt{\frac{d|\BGve|^{2}-(\Trc\BGve)^{2}}{ds^{2}-t^{2}}}\le
  \frac{(ds^{2}-t^{2})|\BGve|^{2}-s^{2}(\Trc\BGve)^{2}}{2t^{2}}+|\BGve|^{2}-\frac{(\Trc\BGve)^{2}}{d}
\end{equation}
Let
\begin{equation}
  \label{ttau}
  t_{d}=\frac{t}{\sqrt{d}s},\quad\tau_{d}=\frac{|\Trc\BGve|}{\sqrt{d}|\BGve|}.
\end{equation}
Then, inequality (\ref{fineq}) becomes
\[
\tau_{d}t_{d}\sqrt{\frac{1-\tau_{d}^{2}}{1-t_{d}^{2}}}\le
  \frac{1-t_{d}^{2}-\tau_{d}^{2}}{2t_{d}^{2}}+1-\tau_{d}^{2}
\]
Dividing both sides by $\sqrt{1-\tau_{d}^{2}}$ we obtain
\begin{equation}
  \label{tauineq}
  \frac{\tau_{d}t_{d}}{\sqrt{1-t_{d}^{2}}}\le\sqrt{1-\tau_{d}^{2}}\left(\frac{1}{2t_{d}^{2}}+1\right)
-\nth{2\sqrt{1-\tau_{d}^{2}}}. 
\end{equation}
We now see that the \rhs\ of (\ref{tauineq}) is a decreasing function
of $\tau_{d}$, while the \lhs\ is an increasing function of
$\tau_{d}$. We also observe that the \rhs\ of (\ref{tauineq}) is a decreasing function of $t_{d}$,
while the \lhs\ is an increasing function of $t_{d}$. Thus, for any
given $\tau_{d}$ to satisfy (\ref{tauineq}) for some $t_{d}$ in a
given set, it is sufficient to verify this inequality for the smallest
admissible value of $t_{d}$. When $\Bc$ is restricted to lie in
$\GD_{\Ga,\Gb}$ the smallest value of $t_{d}$ is
$t_{\min}$, where
\begin{equation}
  \label{tmin}
  t_{\min}^{2}=\frac{\Gth_{\Ga}\Gth_{\Gb}}{d\mu_{0}(\Gth_{\Ga}+\Gth_{\Gb}-d\mu_{0})}.
\end{equation}
Hence, when $t_{d}=t_{\min}$ whether or not $\tau_{d}$ satisfies
(\ref{tauineq}) is decided by whether it satisfies
$\tau_{d}\le\tau_{*}$, where $\tau_{*}$ is the unique solution of 
\begin{equation}
  \label{taueq}
  \frac{\tau_{*}t_{\min}}{\sqrt{1-t_{\min}^{2}}}=
  \sqrt{1-\tau_{*}^{2}}\left(\frac{1}{2t_{\min}^{2}}+1\right)-\nth{2\sqrt{1-\tau_{*}^{2}}}. 
\end{equation}
Squaring both sides of (\ref{taueq}) we obtain a quadratic equation
for $\tau_{*}^{2}$. Solving it we get the unique solution
$\tau_{*}=\sqrt{1-t_{\min}^{2}}$ of (\ref{taueq}). We conclude that
there exists $\Bc\in\GD_{\Ga,\Gb}$, such
that $\av{\Bc,\BGve}=0$ \IFF
\[
0\le\tau_{d}\le\sqrt{1-t_{\min}^{2}}.
\]
Substituting formula (\ref{ttau}) for $\tau_{d}$ and
formula (\ref{tmin}) for $t_{\min}$, we obtain\footnote{As verified by the computer algebra system Maple.} inequality (\ref{Pbar}).
\end{proof}
A curious feature of the set $\bra{P_{\Ga,\Gb}}$ is that for any
$(\BGve_{1},\BGs_{1})\in P_{\Ga,\Gb}$ there is a unique corresponding value of
$\Bc\in\GD_{\Ga,\Gb}$, given by (\ref{csol}). However, for
most $(\BGve_{1},\BGs_{1})\in\bra{P_{\Ga,\Gb}}\setminus P_{\Ga,\Gb}$, there are infinitely many
corresponding values of $\Bc\in\GD_{\Ga,\Gb}$, characterized by
Theorem~\ref{th:Pbar}. Whether $\Bc$ is unique or not,
Corollary~\ref{cor:c2P} says that for every
$(\BGve_{1},\BGs_{1})\in\bra{P_{\Ga,\Gb}}$ there exists $\Bc\in\GD_{\Ga,\Gb}$, such that
\[
\BGs_{1}=(\tns{\Bc}+\mu_{0}T)\BGve_{1}.
\]

\subsection{Proof of Theorem~\ref{th:Kabar}}
\begin{lemma}
  \label{lem:Kab}
$\bb{F}\in\bra{K^{\circ}_{\Ga,\Gb}}$ \IFF
there exists $\Bc\in\GD_{\Ga,\Gb}$, such that
\begin{equation}
  \label{back2c}
  \BGs_{1}=(\tns{\Bc}+\mu_{0}T)\BGve_{1},\quad \BGs_{2}=(\tns{\Bc}+\mu_{0}T)\BGve_{2}. 
\end{equation}
\end{lemma}
\begin{proof}
We note that for every $\bb{F}\in K_{\Ga,\Gb}^{\circ}$ we must have
$(\BGve_{1},\BGs_{1})\in P_{\Ga,\Gb}$, and therefore,
\[
\BGs_{1}=(\tns{\Bc}+\mu_{0}T)\BGve_{1},
\]
where $\Bc\in\GD_{\Ga,\Gb}$ is given by (\ref{csol}). In that case
(\ref{RPN}) implies that
\[
\BGs_{2}=\mu_{0}T\BGve_{2}+\frac{\av{\BGs_{1}-\mu_{0}T\BGve_{1},\BGve_{2}}}{\av{\BGs_{1}-\mu_{0}T\BGve_{1},\BGve_{1}}}(\BGs_{1}-\mu_{0}T\BGve_{1})=\av{\Bc,\BGve_{2}}\Bc,
  \]
and (\ref{back2c}) holds. If $\bb{F}\in \bra{K^{\circ}_{\Ga,\Gb}}\setminus K^{\circ}_{\Ga,\Gb}$,
then, there exists a sequence $\bb{F}_{j}\in K^{\circ}_{\Ga,\Gb}$,
such that $\bb{F}_{j}\to\bb{F}$ as $j\to\infty$. But, as we have just
shown, if $\bb{F}_{j}\in K^{\circ}_{\Ga,\Gb}$, then there exists
$\Bc_{j}\in\GD_{\Ga,\Gb}$, such that
\begin{equation}
  \label{Kborder}
  \BGs^{j}_{1}=(\tns{\Bc_{j}}+\mu_{0}T)\BGve^{j}_{1},\quad
  \BGs^{j}_{2}=(\tns{\Bc_{j}}+\mu_{0}T)\BGve^{j}_{2}. 
\end{equation}
Extracting a convergent subsequence
$\Bc_{j_{k}}\to\Bc\in\GD_{\Ga,\Gb}$, and passing to the limit along
this subsequence in (\ref{Kborder}), we obtain (\ref{back2c}).

Conversely, if (\ref{back2c}) holds for some $\Bc\in\GD_{\Ga,\Gb}$,
then (\ref{RPN}) is very easy to verify. If $(\BGve_{1},\BGs_{1})\in
P_{\Ga,\Gb}$, then $\bb{F}\in K^{\circ}_{\Ga,\Gb}$. If $(\BGve_{1},\BGs_{1})\in
\bra{P_{\Ga,\Gb}}\setminus P_{\Ga,\Gb}$, then $\av{\Bc,\BGve_{1}}=0$
and we define the following sequences
\[
\BGve_{1}^{j}=\BGve_{1}+\Gd_{j}\frac{\Bc}{|\Bc|},
\]
where $\Gd_{j}>0$ and $\Gd_{j}\to 0$, as $j\to\infty$;
\[
\BGs_{1}^{j}=(\tns{\Bc}+\mu_{0}T)\BGve^{j}_{1},
\]
and $\BGve_{2}^{j}=\BGve_{2}$, $\BGs_{2}^{j}=\BGs_{2}$. It is clear
that (\ref{back2c}) holds for $\BGve_{i}^{j}$, $\BGv_{i}^{j}$,
$i=1,2$, $j\ge 1$, while $(\BGve_{1}^{j},\BGs_{1}^{j})\in
P_{\Ga,\Gb}$. Thus, $\BF_{j}\in K^{\circ}_{\Ga,\Gb}$ and therefore,
\[
\bb{F}=\lim_{j\to\infty}\bb{F}_{j}\in\bra{K^{\circ}_{\Ga,\Gb}}.
\]
\end{proof}

In order to give a more explicit description of WSPDI (\ref{RPNPDI})
we desire to have a more explicit characterization of $\bra{K_{\Ga,\Gb}^{\circ}}$.
\begin{theorem}
  \label{th:Kbar}
  $\bb{F}=\mat{\BGve_{1}}{\BGve_{2}}{\BGs_{1}}{\BGs_{2}}\in\bra{K_{\Ga,\Gb}^{\circ}}$
  \IFF
  $(\BGve_{i},\BGs_{i})\in\bra{P_{\Ga,\Gb}}$, $i=1,2$; the
  block-components of $\bb{F}$ satisfy (\ref{RPN}) and (\ref{Betti})
  or, if $\bb{F}$ has the form (\ref{F00})
then $\bb{F}\in\bra{K_{\Ga,\Gb}^{\circ}}$ \IFF there exists
$\Bc\in\GD_{\Ga,\Gb}$, such that
\begin{equation}
  \label{e00}
  \av{\BGve_{1},\Bc}=\av{\BGve_{2},\Bc}=0.
\end{equation}
\end{theorem}
\begin{proof}
  By Lemma~\ref{lem:Kab}, if $\bb{F}\in\bra{K_{\Ga,\Gb}^{\circ}}$, then
  then (\ref{back2c}) holds with some $\Bc\in\GD_{\Ga,\Gb}$. Hence,
  (\ref{RPN}) holds and
  \[
\av{\BGs_{1},\BGve_{2}}=\av{\SFC\BGve_{1},\BGve_{2}}=\av{\BGve_{1},\SFC\BGve_{2}}=\av{\BGve_{1},\BGs_{2}}.
  \]
Also, according to Corollary~\ref{cor:c2P}, $(\BGve_{i},\BGs_{i})\in\bra{P_{\Ga,\Gb}}$, $i=1,2$.
Finally, if $\bb{F}$ has the form (\ref{F00}) then there exists
$\bb{F}_{j}\in K_{\Ga,\Gb}^{\circ}$, such that $\bb{F}_{j}\to \bb{F}$,
as $j\to\infty$. But then there exists $\Bc_{j}\in\GD_{\Ga,\Gb}$, such
that $\bb{F}_{j}$ satisfies (\ref{back2c}) with $\Bc=\Bc_{j}$, for all $j\ge
1$. Extracting a convergent subsequence
$\Bc_{j_{k}}\to\Bc\in\GD_{\Ga,\Gb}$, we conclude that $\bb{F}$
satisfies (\ref{back2c}). But then
\[
\mu_{0}T\BGve_{i}=\BGs_{i}=(\tns{\Bc}+\mu_{0}T)\BGve_{i}.
\]
We conclude that (\ref{e00}) holds.

Conversely, suppose that $(\BGve_{i},\BGs_{i})\in\bra{P_{\Ga,\Gb}}$,
$i=1,2$, and (\ref{RPN}) holds. If $(\BGve_{1},\BGs_{1})\in
P_{\Ga,\Gb}$, then, by definition $\bb{F}\in K_{\Ga,\Gb}^{\circ}$. If $(\BGve_{1},\BGs_{1})\in
\bra{P_{\Ga,\Gb}}\setminus P_{\Ga,\Gb}$, then by Lemma~\ref{lem:degen} $\BGs_{1}=\mu_{0}T\BGve_{1}$.
If $(\BGve_{2},\BGs_{2})\in P_{\Ga,\Gb}$,
then, there exists (a unique) $\Bc\in\GD_{\Ga,\Gb}$, such that
\[
\BGs_{2}=(\tns{\Bc}+\mu_{0}T)\BGve_{2},\quad\av{\Bc,\BGve_{2}}\not=0.
\]
But then equation (\ref{Betti}) implies that
\[
\av{\Bc,\BGve_{2}}\av{\Bc,\BGve_{1}}+\mu_{0}\av{T\BGve_{2},\BGve_{1}}=\mu_{0}\av{T\BGve_{1},\BGve_{2}}.
\]
Since $T$ is a self-adjoint operator, and $\av{\Bc,\BGve_{2}}\not=0$,
we conclude that $\av{\Bc,\BGve_{1}}$. But then we also have
\[
\BGs_{1}=(\tns{\Bc}+\mu_{0}T)\BGve_{1},
\]
establishing (\ref{back2c}). By Lemma~\ref{lem:Kab} we conclude that
$\bb{F}\in\bra{K_{\Ga,\Gb}^{\circ}}$. The remaining case (\ref{F00})
trivially satisfies (\ref{back2c}) with $\Bc\in\GD_{\Ga,\Gb}$
satisfying (\ref{e00}). Hence, by Lemma~\ref{lem:Kab}, $\bb{F}\in\bra{K_{\Ga,\Gb}^{\circ}}$.
\end{proof}

\begin{lemma}
  \label{lem:F00}
  There exists $\Bc\in\GD_{\Ga,\Gb}$, satisfying (\ref{e00}) \IFF
  $\BGve_{1}$ satisfies (\ref{Pbar}) and (\ref{e1e2}).
\end{lemma}
\begin{proof}
Suppose that there exists $\Bc\in\GD_{\Ga,\Gb}$, satisfying
(\ref{e00}). Then 
\[
\forall \Gl\in\bb{R}\ \av{\Bc,\BGve_{1}+\Gl\BGve_{2}}=0.
\]
Therefore, by Theorem~\ref{th:Pbar} $Q(\BGve_{1}+\Gl\BGve_{2})\ge 0$
for all $\Gl\in\bb{R}$, where
\[
Q(\BGve)=\Gk|\BGve|^{2}-(\Trc\BGve)^{2}.
\]
Equivalently,
\begin{equation}
  \label{qp}
    \Gl^{2}Q(\BGve_{2})+2\Gl B(\BGve_{1},\BGve_{2})+Q(\BGve_{1})\ge 0, 
\end{equation}
for all $\Gl\in\bb{R}$, where
\[
B(\BGve_{1},\BGve_{2})=\Gk\av{\BGve_{1},\BGve_{2}}-(\Trc\BGve_{1})(\Trc\BGve_{2}).
\]
Therefore, $Q(\BGve_{1})\ge 0$ and the discriminant of the the quadratic polynomial on the
\lhs\ of (\ref{qp}) must be non-positive, which is equivalent to
(\ref{e1e2}).

Conversely, suppose that (\ref{e1e2}) holds and $\BGve_{1}$ satisfies (\ref{Pbar}). Then inequality
(\ref{qp}) holds for all $\Gl\in\bb{R}$, which is equivalent to
$Q(\BGve_{1}+\Gl\BGve_{2})\ge 0$. By Theorem~\ref{th:Pbar} for every
$\Gl\in\bb{R}$ the intersection of the hyperplane
$\av{\Bc,\BGve_{1}+\Gl\BGve_{2}}=0$ with $\GD_{\Ga,\Gb}$ is non-empty.
Now, suppose that there is no $\Bc\in\GD_{\Ga,\Gb}$, such that
(\ref{e00}) holds. Consider a linear map
$\BA:\Sym(\bb{R}^{d})\to\bb{R}^{2}$, defined by
\[
\BA\Bc=[\av{\Bc,\BGve_{1}}, \av{\Bc,\BGve_{2}}].
\]
By Lemma~\ref{lem:cx} the image $D_{\Ga,\Gb}=\BA\GD_{\Ga,\Gb}$ is
a compact, convex subset of $\bb{R}^{2}$. By our assumption
$(0,0)\not\in D_{\Ga,\Gb}$. Therefore, there exists a line $x+\Gl y=0$
that does not intersect $D_{\Ga,\Gb}$. That means that there is no
$\Bc\in\GD_{\Ga,\Gb}$, such that
\[
\av{\Bc,\BGve_{1}}+\Gl \av{\Bc,\BGve_{2}}=0.
\]
But this means that the intersection of the hyperplane
$\av{\Bc,\BGve_{1}+\Gl\BGve_{2}}=0$ with $\GD_{\Ga,\Gb}$ is empty,
which was shown to not be the case. Therefore,
$(0,0)\in D_{\Ga,\Gb}$, i.e. there exists $\Bc\in\GD_{\Ga,\Gb}$, such
that (\ref{e00}) holds.
\end{proof}

\def\cprime{$'$} \ifx \cedla \undefined \let \cedla = \c \fi\ifx \cyr
  \undefined \let \cyr = \relax \fi\ifx \cprime \undefined \def \cprime
  {$\mathsurround=0pt '$}\fi\ifx \prime \undefined \def \prime {'}
  \fi\def\Ya{Ya} \ifx \bblindex \undefined \def \bblindex #1{} \fi\ifx
  \bblindex \undefined \def \bblindex #1{} \fi\ifx \bbljournal \undefined \def
  \bbljournal #1{{\em #1}\index{#1@{\em #1}}} \fi\ifx \bblnumber \undefined
  \def \bblnumber #1{{\bf #1}} \fi\ifx \bblvolume \undefined \def \bblvolume
  #1{{\bf #1}} \fi\ifx \noopsort \undefined \def \noopsort #1{} \fi

\end{document}